\documentclass[11pt,letterpaper]{article}
\usepackage[T1]{fontenc}
\usepackage{lmodern,microtype}
\usepackage[margin=1in]{geometry}
\usepackage{amsmath,amssymb,amsthm,mathtools,booktabs,array}
\usepackage{tikz}
\usepackage[hidelinks]{hyperref}
\usepackage{enumitem,needspace}
\hypersetup{pdftitle={Finite-step realizations of extremal graphon eigenvalues},pdfauthor={Linyuan Lu},pdfsubject={Extremal spectral graph theory},pdfkeywords={graphons, spectral extrema, Pareto maxima, projection constants}}
\allowdisplaybreaks[2]
\AddToHook{cmd/subsection/before}{\Needspace{8\baselineskip}}
\AddToHook{env/theorem/before}{\Needspace{5\baselineskip}}
\AddToHook{env/proposition/before}{\Needspace{5\baselineskip}}
\AddToHook{env/corollary/before}{\Needspace{5\baselineskip}}
\AddToHook{env/lemma/before}{\Needspace{4\baselineskip}}
\setlist{itemsep=2pt,topsep=4pt}
\newtheorem{theorem}{Theorem}[section]
\newtheorem*{minmaxtheorem}{Courant--Fischer min--max theorem}
\newtheorem{lemma}[theorem]{Lemma}
\newtheorem{proposition}[theorem]{Proposition}
\newtheorem{corollary}[theorem]{Corollary}
\theoremstyle{definition}
\newtheorem{definition}[theorem]{Definition}

\theoremstyle{remark}

\newcommand{\RR}{\mathbb R}

\newcommand{\diag}{\operatorname{diag}}
\DeclareMathOperator{\argmax}{arg\,max}
\DeclareMathOperator{\tr}{tr}

\title{Finite-step realizations of extremal graphon eigenvalues}
\author{Linyuan Lu
\thanks{University of South Carolina, Columbia, SC.
Email: \texttt{lu@math.sc.edu}. The author is partially supported by NSF grants
DMS-2038080 and DMS-2601952.}}
\date{}
\begin{document}
\maketitle
\begin{abstract}
  We study which eigenvalue tuples of a graphon can be realized on a bounded number of parts. For fixed indices at the two ends of the spectrum, every locally Pareto-maximal tuple of eigenvalue magnitudes of an ordinary graphon has a $\{0,1\}$-valued step realization. In the signed model every such tuple has a $\{-1,1\}$-valued step realization. Let $r,s$ be the largest selected indices on the two sides, with zero for an empty set, and put $d=r+s$ and $k=\max(r,s)$. In both models the logarithm of a sufficient part count is at most $d\log d+O(d)$ for mixed indices and $(1+o(1))\sqrt{k\log k}$ for indices of one sign. These bounds apply to every local maximizer of an objective admitting a positive first-order expansion relative to the feasible set. If such an objective agrees on the feasible set with a semialgebraic function given over the real algebraic numbers, one can compute the maximum, the set of maximizing tuples and one realizing template exactly. For each maximizing tuple, rounding the part masses gives $n$-vertex graphs in the corresponding model whose normalized eigenvalue tuples approximate it within $O(1/n)$.
% We also identify the limiting extremal value for continuous positively homogeneous objectives. For the maximal real projection constant $c_k$, we improve the upper bound of Kumar, Mohar, Mojallal and Pragada on the ambient dimension needed for stabilization from $2^k\binom{k+1}{2}$ to $\exp\!\bigl((1+o(1))\sqrt{k\log k}\bigr)$ as $k\to\infty$.
\end{abstract}

\section{Introduction and main results}
Let $\lambda_1(G)\ge\cdots\ge\lambda_n(G)$ be the adjacency eigenvalues of a simple graph on $n$ vertices. Nikiforov proved that the maximum of any fixed linear combination of eigenvalues at the two ends of the spectrum, divided by $n$, has a limit as $n\to\infty$. His theorem also allows terms from the complement~\cite{Nikiforov}. The theory of dense graph limits~\cite{LovaszSzegedy,Lovasz} places these limits in a compact space of kernels. Borgs, Chayes, Lov\'asz, S\'os and Vesztergombi developed the cut metric for weighted graph convergence~\cite{BCLSV1} and proved convergence of both ends of the normalized spectrum~\cite[Theorems 6.6 and 6.7]{BCLSV2}. When an extremal graphon has finitely many parts and its block values are endpoints, rounding its part masses gives asymptotically optimal graphs by blowing up a single matrix.

For a graphon $W$, let $\mu_i(W)$ denote the $i$th largest positive eigenvalue of its integral operator and let $\nu_j(W)$ denote the magnitude of its $j$th most negative eigenvalue. We count multiplicities and pad each list with zeros. For $1\le k\le n$, write $L_k(n)=\max_{|V(G)|=n}\lambda_k(G)$ over simple graphs. Powers studied the connected case~\cite{Powers89}, and Hong asked for sharp bounds in terms of $k$ and $n$ for general graphs~\cite{Hong93}. Nikiforov proved that the limit $\ell_k=\lim_{n\to\infty}L_k(n)/n$ exists for every fixed $k$ and that $\ell_k\sim1/(2\sqrt{k})$ as $k\to\infty$~\cite[Theorems 2.5, 2.6 and 2.9]{NikExtrema}. In graphon language, $\ell_k=\max_W\mu_k(W)$ over ordinary graphons. Theorem~\ref{thm:purebounds} gives a $\{0,1\}$-valued step graphon attaining this maximum with at most $\exp((1+o(1))\sqrt{k\log k})$ parts as $k\to\infty$.

Hong proved $\lambda_2(G)\le n/2-1$~\cite{Hong88}. The sign-domain bound of Powers~\cite{Powers88,Powers89} gives $L_2(n)=\lfloor n/2\rfloor-1$, attained by two disjoint cliques whose orders differ by at most one. For $k=3$, Leonida and Li constructed equality examples and treated several graph classes~\cite{LeonidaLi}, and Li improved the general asymptotic upper bound~\cite{LiThird}. Tang proved $L_3(n)\le n/3-1$, with equality whenever $3\mid n$~\cite[Theorem 1.4]{TangThird}. Sivashankar, Tang and Wakhare subsequently obtained this bound as part of their general inequality~\cite{STW}. For $k=4$, Linz obtained $\ell_4\ge(1+\sqrt5)/12$ by replacing each vertex of the icosahedral graph with a clique of the same order~\cite[Theorem 2]{Linz}. Kumar, Mohar, Mojallal and Pragada proved that $L_4(n)\le(1+\sqrt5)n/12-1$ for every $n\ge4$. Equality holds precisely when $12\mid n$, and the equal clique blow-up of the icosahedral graph is then the unique maximizing graph up to isomorphism~\cite[Theorem 1.8]{KMMPkth}.

Two extremal problems for sums and differences of eigenvalues motivate our finite-step reduction. Gernert conjectured that $\lambda_1(G)+\lambda_2(G)\le n$ and verified the inequality for several classes, including regular, planar, toroidal, complete multipartite and triangle-free graphs~\cite{EMNA}. Write $S(n)=\max_{|V(G)|=n}(\lambda_1(G)+\lambda_2(G))$. Nikiforov~\cite{Nikiforov} disproved the conjecture by showing that, for $n\ge21$,
\[
 \frac{29+\sqrt{329}}{42}\,n-25 < S(n)\le \frac{2}{\sqrt{3}}\,n.
\]
Ebrahimi, Mohar, Nikiforov and Sheikh Ahmady constructed graphs with spectral sum $8n/7-2$ when $7\mid n$. Their matrix bound, applied to $A(G)+I_n$, gives
\[
 S(n)\le\left(\tfrac12+\sqrt{5/12}\right)n-2
 \qquad(n\ge2).
\]
They conjectured that $S(n)\le 8n/7$~\cite{EMNA}. Kumar, Liu, Monterde, Pragada and Tait proved this bound and showed that $\lim_{n\to\infty}S(n)/n=8/7$~\cite{KLMPT}. Their proof first reduces the graphon problem to at most six parts. An extremal graphon has three parts of masses $2/7,2/7,3/7$ and equals one everywhere except between the first two parts. Huang and Wei determined the exact finite maximum for $n\ge5$~\cite{HW}.

For the spread $\lambda_1-\lambda_n$, Gregory, Hershkowitz and Kirkland conjectured that the maximizing graph is the join of a clique of order $\lfloor 2n/3\rfloor$ and an independent set of order $\lceil n/3\rceil$~\cite{GHK}. Breen, Riasanovsky, Tait and Urschel reduced the graphon problem to at most seven parts, proved uniqueness of the finite maximizer for all sufficiently large $n$, and obtained the limiting normalized spread $2/\sqrt3$~\cite{BRTU}.

Computational investigations, theses and broader accounts of spectral extremal problems include~\cite{Aouchiche2008,Riasanovsky2021,Stanic2015,Stevanovic2014,Urschel2021}. Extremal spread and related least-eigenvalue problems have been studied for cacti~\cite{AP2015}, unicyclic graphs~\cite{FWG2008,Wu-Shu2010} and bicyclic graphs~\cite{PBA2009}, including unicyclic graphs with prescribed matching number~\cite{LZZ2007} and bicyclic graphs with prescribed girth~\cite{WZS2013}. Further results cover bipartite~\cite{BRTU}, outerplanar~\cite{GBT2022,LLLW2022}, planar~\cite{LLLW2022}, $K_{2,t}$-minor-free~\cite{LLW2023} and $K_{s,t}$-minor-free graphs~\cite{LLW2025,LLW2026+}. Liu and Liu gave general bounds on adjacency spread~\cite{Liu-Liu2009}. You and Liu studied the corresponding problem for the Laplacian~\cite{You-Liu2012}.

Brooks, Linz and Lu studied the higher gaps $\lambda_{i+1}-\lambda_{n-j}$. In particular, the limiting maxima of $(\lambda_2-\lambda_n)/n$ and $(\lambda_3-\lambda_{n-1})/n$ are $1/\sqrt2$ and $1/2$, respectively~\cite{BLL}.

\begin{figure}[htbp]
\centering
\begingroup
\definecolor{fsrTeal}{HTML}{175E54}
\definecolor{fsrPaleTeal}{HTML}{BDDFD4}
\definecolor{fsrAxis}{HTML}{454945}
\begin{tikzpicture}[x=4.25cm,y=6.05cm,font=\footnotesize,
  fsr boundary/.style={draw=fsrTeal,line width=.75pt,line join=round},
  fsr axis/.style={draw=fsrAxis,line width=.36pt},
  fsr tick/.style={text=fsrAxis,inner sep=1.7pt,font=\scriptsize}]
\def\fsrLeft{%
      (0,0) -- (0.5,0.5) -- (0.515266,0.494773) -- (0.530296,0.489353) -- (0.545089,0.483751) --
      (0.559645,0.477976) -- (0.573964,0.472034) -- (0.588047,0.465935) -- (0.601893,0.459685) -- (0.615503,0.453293) --
      (0.628876,0.446764) -- (0.642012,0.440105) -- (0.654911,0.433323) -- (0.667574,0.426423) -- (0.68,0.419411) --
      (0.692189,0.412293) -- (0.704142,0.405074) -- (0.715858,0.39776) -- (0.727337,0.390354) -- (0.73858,0.382863) --
      (0.749586,0.37529) -- (0.760355,0.36764) -- (0.770888,0.359918) -- (0.781183,0.352127) -- (0.791243,0.344273) --
      (0.801065,0.336358) -- (0.810651,0.328387) -- (0.82,0.320363) -- (0.829112,0.312291) -- (0.837988,0.304174) --
      (0.846627,0.296015) -- (0.85503,0.287819) -- (0.863195,0.279587) -- (0.871124,0.271324) -- (0.878817,0.263034) --
      (0.886272,0.254718) -- (0.893491,0.24638) -- (0.900473,0.238024) -- (0.907219,0.229652) -- (0.913728,0.221267) --
      (0.92,0.212873) -- (0.926036,0.204472) -- (0.931834,0.196066) -- (0.937396,0.18766) -- (0.942722,0.179255) --
      (0.947811,0.170854) -- (0.952663,0.162461) -- (0.957278,0.154077) -- (0.961657,0.145705) -- (0.965799,0.137348) --
      (0.969704,0.129009) -- (0.973373,0.120689) -- (0.976805,0.112393) -- (0.98,0.104121) -- (0.982959,0.095877) --
      (0.98568,0.087663) -- (0.988166,0.079482) -- (0.990414,0.071336) -- (0.992426,0.063228) -- (0.994201,0.055159) --
      (0.99574,0.047133) -- (0.997041,0.039151) -- (0.998107,0.031217) -- (0.998935,0.023332) -- (0.999527,0.0155) --
      (0.999882,0.007721) -- (1,0)}
% On the curved boundary set t = mu_3/mu_2.
\def\fsrMiddle{%
  (0,0) -- ({1/3},{1/3}) -- plot[domain=1:0,samples=65,variable=\t]
    ({(1+\t)/(2*(1+\t+\t*\t))},{\t*(1+\t)/(2*(1+\t+\t*\t))})}
\def\fsrRight{%
      (0,0) -- (0.5,0.5) -- (0.515481,0.494697) -- (0.530422,0.489307) -- (0.544836,0.48385) --
      (0.558734,0.478345) -- (0.572133,0.472809) -- (0.585046,0.467257) -- (0.597488,0.461701) -- (0.609475,0.456155) --
      (0.621023,0.450628) -- (0.632147,0.445129) -- (0.642861,0.439666) -- (0.653182,0.434247) -- (0.663123,0.428876) --
      (0.672699,0.42356) -- (0.681925,0.418303) -- (0.690813,0.413109) -- (0.699378,0.407981) -- (0.707632,0.40292) --
      (0.715588,0.397931) -- (0.723258,0.393014) -- (0.730653,0.38817) -- (0.737784,0.383401) -- (0.744663,0.378707) --
      (0.751299,0.374089) -- (0.757703,0.369547) -- (0.763884,0.36508) -- (0.76985,0.360689) -- (0.775612,0.356373) --
      (0.781176,0.352133) -- (0.786552,0.347966) -- (0.791747,0.343872) -- (0.796768,0.339851) -- (0.801621,0.335902) --
      (0.806315,0.332023) -- (0.810855,0.328215) -- (0.815247,0.324474) -- (0.819497,0.320801) -- (0.823859,0.317629) --
      (0.828101,0.314505) -- (0.832227,0.311429) -- (0.836241,0.308401) -- (0.840146,0.30542) -- (0.843945,0.302486) --
      (0.847643,0.299596) -- (0.851241,0.296751) -- (0.854744,0.29395) -- (0.858154,0.291192) -- (0.861475,0.288477) --
      (0.864708,0.285803) -- (0.867856,0.28317) -- (0.870923,0.280577) -- (0.873911,0.278024) -- (0.876821,0.27551) --
      (0.879657,0.273034) -- (0.882421,0.270595) -- (0.885115,0.268193) -- (0.887741,0.265827) -- (0.890302,0.263497) --
      (0.892798,0.261201) -- (0.895232,0.25894) -- (0.897606,0.256712) -- (0.899922,0.254517) -- (0.902181,0.252355) --
      (0.904385,0.250224) -- (0.906536,0.248125) -- (0.908635,0.246056) -- (0.910684,0.244017) -- (0.915425,0.239155) --
      (0.920028,0.234195) -- (0.924493,0.229138) -- (0.928818,0.223989) -- (0.933006,0.218748) -- (0.937056,0.213421) --
      (0.940969,0.208009) -- (0.944745,0.202515) -- (0.948384,0.196942) -- (0.951889,0.191293) -- (0.955259,0.185572) --
      (0.958495,0.17978) -- (0.961598,0.17392) -- (0.96457,0.167996) -- (0.967411,0.162011) -- (0.970122,0.155966) --
      (0.972705,0.149865) -- (0.97516,0.143711) -- (0.97749,0.137507) -- (0.979695,0.131254) -- (0.981777,0.124956) --
      (0.983737,0.118616) -- (0.985576,0.112236) -- (0.987297,0.105818) -- (0.9889,0.099366) -- (0.990388,0.092881) --
      (0.991762,0.086366) -- (0.993022,0.079824) -- (0.994173,0.073257) -- (0.995214,0.066667) -- (0.996147,0.060056) --
      (0.996975,0.053428) -- (0.997698,0.046783) -- (0.99832,0.040125) -- (0.998841,0.033455) -- (0.999263,0.026775) --
      (0.999588,0.020088) -- (0.999818,0.013395) -- (0.999955,0.006698) -- (1,0)}
\begin{scope}[xshift=0.0cm]
  \fill[fsrPaleTeal] \fsrLeft -- cycle;
  \draw[fsr boundary] \fsrLeft;

  \draw[fsr axis] (0,.545) -- (0,0) -- (1.015,0);
  \foreach \x/\v in {0/0,.5/{1/2},1/1}{
     \draw[fsr axis] (\x,0) -- ++(0,-.011);
     \node[fsr tick,anchor=north] at (\x,-.012) {$\v$};
  }
  \foreach \y/\v in {.25/{1/4},.5/{1/2}}{
     \draw[fsr axis] (0,\y) -- ++(-.013,0);
     \node[fsr tick,anchor=east] at (-.012,\y) {$\v$};
  }
  \node[inner sep=1pt,anchor=south] at (.5,.572) {Second largest, $\mu_2$};
  \node[anchor=north,inner sep=1.4pt] at (.5,-.085) {Largest eigenvalue, $\mu_1$};
\end{scope}
\begin{scope}[xshift=5.1cm,x=8.5cm]
  \fill[fsrPaleTeal] \fsrMiddle -- cycle;
  \draw[fsr boundary] \fsrMiddle;

  \draw[fsr axis] (0,.545) -- (0,0) -- (.5075,0);
  \foreach \x/\v in {0/0,{1/3}/{1/3},.5/{1/2}}{
     \draw[fsr axis] (\x,0) -- ++(0,-.011);
     \node[fsr tick,anchor=north] at (\x,-.012) {$\v$};
  }
  \foreach \y/\v in {{1/3}/{1/3},.5/{1/2}}{
     \draw[fsr axis] (0,\y) -- ++(-.0065,0);
     \node[fsr tick,anchor=east] at (-.006,\y) {$\v$};
  }
  \node[inner sep=1pt,anchor=south] at (.25,.572) {Third largest, $\mu_3$};
  \node[anchor=north,inner sep=1.4pt] at (.25,-.085) {Second largest, $\mu_2$};
\end{scope}
\begin{scope}[xshift=10.2cm]
  \fill[fsrPaleTeal] \fsrRight -- cycle;
  \draw[fsr boundary] \fsrRight;

  \draw[fsr axis] (0,.545) -- (0,0) -- (1.015,0);
  \foreach \x/\v in {0/0,.5/{1/2},1/1}{
     \draw[fsr axis] (\x,0) -- ++(0,-.011);
     \node[fsr tick,anchor=north] at (\x,-.012) {$\v$};
  }
  \foreach \y/\v in {.25/{1/4},.5/{1/2}}{
     \draw[fsr axis] (0,\y) -- ++(-.013,0);
     \node[fsr tick,anchor=east] at (-.012,\y) {$\v$};
  }
  \node[inner sep=1pt,anchor=south] at (.5,.572) {Magnitude of least, $\nu_1$};
  \node[anchor=north,inner sep=1.4pt] at (.5,-.085) {Largest eigenvalue, $\mu_1$};
\end{scope}
\end{tikzpicture}
\endgroup
\caption{Feasible eigenvalue pairs for ordinary graphons. The first two panels have elliptic outer arcs. In the right panel the upper boundary follows the diagonal to $(1/2,1/2)$ and then follows three algebraic arcs.}
\label{fig:ordinary-pairs}
\end{figure}
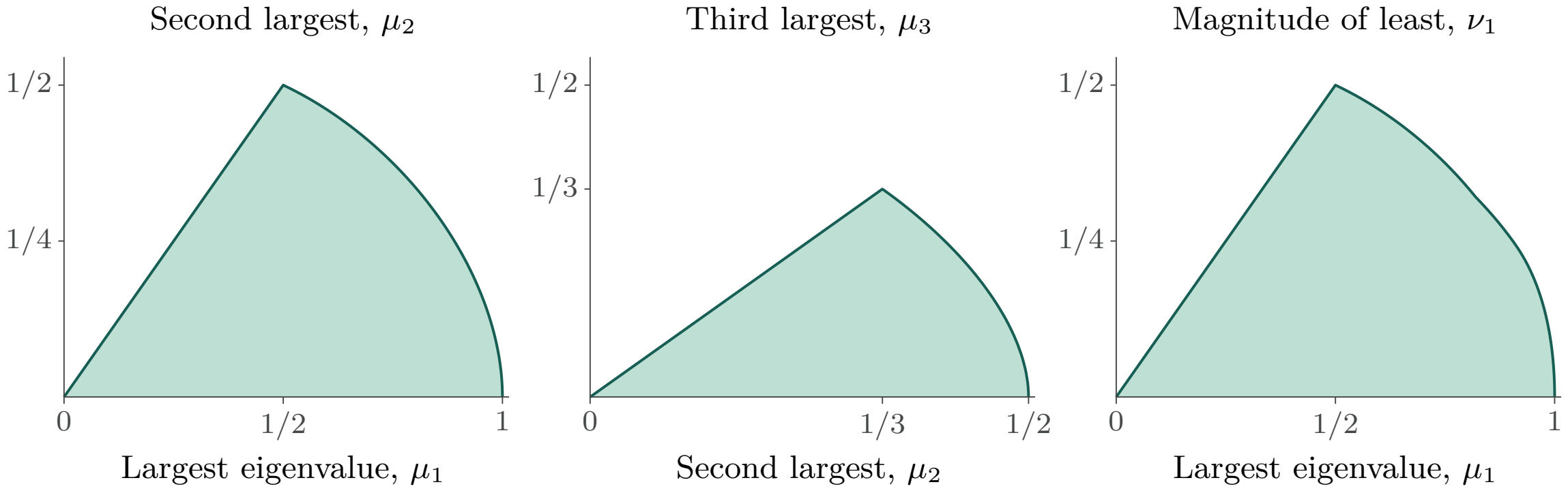

Paulin determined the feasible regions of $(\mu_1,\mu_2)$ and $(\mu_2,\mu_3)$~\cite[Corollary~2.1]{Paulin}, shown in Figure~\ref{fig:ordinary-pairs}. For the first pair his boundary construction joins two disjoint cliques of equal mass to a third clique. For the second pair it adds a fourth clique as a separate component. Scaling these kernels fills each region, so three parts suffice for every pair in the first region and four for every pair in the second. For the weighted spread, Hou and Lu determined the feasible region of $(\mu_1,\nu_1)$ and its support function. Every pair in this nonconvex region is realized by a scalar multiple of a $\{0,1\}$-valued step graphon on at most three parts, and some choices of strictly positive weights require three~\cite[Theorems 1.1 and 1.2]{HouLu}.

\Needspace{8\baselineskip}
Write $(x,y)$ for the horizontal and vertical coordinates in Figure~\ref{fig:ordinary-pairs}. In each panel $0\le y\le x\le1$. Within this sector the first two regions are given by
\[
\begin{aligned}
  x^2+xy+2y^2 &\le x+y
     &&\text{for }(\mu_1,\mu_2) \quad\text{(left)},\\
  2(x^2+xy+y^2) &\le x+y
     &&\text{for }(\mu_2,\mu_3) \quad\text{(middle)}.
\end{aligned}
\]
The middle inequality also describes exactly the feasible pairs $(\nu_1,\nu_2)$ of negative eigenvalue magnitudes, as shown in the proof of Theorem~\ref{thm:small-prefix}.

The right-hand region for $(\mu_1,\nu_1)$ is the union of the left-hand region and the following set from the path family of Hou and Lu~\cite[Section~5.1]{HouLu}. Take $0<y<x$, put $k=x/y$, and require that for some $0\le u<1/k$,
\[
 y\left(\frac{k-1}{1-u}
       +\frac{(k-u)(1-ku)}{k-1}
       +\frac{k(k-1)u}{(k-u)(1-ku)}\right)\le1 .
\]

Signed graphons, with values in $[-1,1]$ as in Lee and Sch\"ulke~\cite{LeeSchulke}, also arise in the study of projection constants of real Banach spaces. The Chalmers--Lewicki variational formula expresses the maximal relative projection constant of an $r$-dimensional subspace of $\ell_\infty^n$ through the sum of the $r$ largest eigenvalues of a weighted symmetric sign matrix~\cite{CL,KMMP}. Foucart and Skrzypek give both the weighted formula and the associated equal-weight extremal problem~\cite[Theorem 1]{FS}. For $r=2$ the maximal absolute constant is $4/3$, as conjectured by Gr\"unbaum~\cite{Grunbaum} and proved by Chalmers and Lewicki~\cite{CL}. Basso asked whether a finite ambient dimension suffices in every dimension~\cite[Question A]{BassoCorr}. Kumar, Mohar, Mojallal and Pragada proved that the relative constant equals the maximal absolute projection constant as soon as $n\ge 2^r\binom{r+1}{2}$~\cite{KMMP}. Writing $c_r$ for the maximal absolute projection constant among real $r$-dimensional Banach spaces, Sivashankar, Tang and Wakhare~\cite[Theorem 2.1]{STW} proved, using the projection-constant bound of Der\k{e}gowska and Lewandowska~\cite{DL}, that for $2\le k\le n$,
\[
 L_k(n)\le \frac{c_{k-1}}{2(k-1)}n-1
 \le \frac{(k-2)\sqrt{k+1}+2}{2k(k-1)}n-1 .
\]
The last coefficient equals $\ell_k$ for $k\in\{2,3,4,8,24\}$~\cite{Linz,STW}. The stabilization result of~\cite{KMMP} concerns the sum with equal positive coefficients. Our part bounds depend only on the two index sets and cover every maximizing tuple of every admissible objective.

We vary the part masses while preserving the Gram matrices of the positive and negative eigenfunctions, extending perturbation arguments from spectral sums, weighted spread and projection constants~\cite{KLMPT,HouLu,KMMP}. Connectedness lets us pass from finite approximations to an exact realization of a prescribed locally Pareto-maximal tuple. For mixed indices the Yao--Yao partition theorem~\cite{YaoYao,Lehec} gives sets of parts with constant block values between them, whose masses we vary simultaneously. For indices of one sign we count acute pairs in a spherical cap. For admissible objectives given by semialgebraic formulas, real quantifier elimination~\cite{BCR,BPR} then describes the maximum and all maximizing tuples.

Let $I$ and $J$ be finite subsets of the positive integers with $I\cup J\ne\varnothing$. The selected tuple of a kernel $W$ is
\[
   \pi_{I,J}(W)=\big((\mu_i(W))_{i\in I},(\nu_j(W))_{j\in J}\big).
\]
Let $F_{I,J}$ denote its feasible set over ordinary graphons and $F^{\pm}_{I,J}$ the corresponding set for signed graphons. Set
\begin{equation}\label{eq:indices}
 r=\max(I\cup\{0\}),\qquad s=\max(J\cup\{0\}),\qquad
 d=r+s,\qquad D=\binom{r+1}{2}+\binom{s+1}{2}.
\end{equation}
In statements for both models, $F\subseteq\RR^{|I|+|J|}$ denotes the corresponding feasible set.

A tuple $x\in F$ is \emph{locally Pareto-maximal} if some neighborhood of $x$ contains no other $y\in F$ with $y\ge x$ coordinatewise. Let $M_{I,J}$ be the least integer $m$ such that every locally Pareto-maximal tuple in $F_{I,J}$ is realized by a $\{0,1\}$-valued step graphon on at most $m$ parts. Define $M^\pm_{I,J}$ analogously for $F^\pm_{I,J}$, using $\{-1,1\}$-valued step graphons. We take the value $+\infty$ if no such integer exists.

\begin{theorem}[Finite-step reduction]\label{thm:main}
Both $M_{I,J}$ and $M^\pm_{I,J}$ are finite. Suppose $h:F\to\RR$ admits a positive first-order expansion relative to $F$ in the sense of Definition~\ref{def:derivative}. Then every local maximizer of $h$ on $F$ is locally Pareto-maximal and has a step realization within the corresponding part bound.
\end{theorem}

The hypothesis holds, for example, if $h$ is the restriction of a function differentiable on an open neighborhood of $F$ whose partial derivatives are strictly positive on $F$. Its gradient gives the coefficients of the expansion, including at boundary points. For a positive linear combination of the selected magnitudes, the weights may occur in any order.

Let $R(u,v)$ be the least $n$ such that every graph on $n$ vertices has an independent set of size $u$ or a clique of size $v$.

\begin{theorem}[Part bounds for mixed indices]\label{thm:mixedbounds}
Suppose $I,J\ne\varnothing$. Let $r,s,d,D$ be as in~\eqref{eq:indices} and $k=\max(r,s)$. For each integer $L\ge0$ put $t_L=k+1+\lfloor D/2^L\rfloor$. Then
\begin{equation}\label{eq:introhier}
 \max\{M_{I,J},M^\pm_{I,J}\}
 \le \min_{\substack{L\in\mathbb Z\\0\le L\le\lfloor\log_2 D\rfloor+1}}
           \bigl(2^{dL}R(t_L,t_L)-1\bigr).
\end{equation}

A suitable choice of $L$ and $t=t_L$ gives the simpler bound
\[
 \max\{M_{I,J},M^\pm_{I,J}\}
 <4^k\left(\frac{4D}{d}\right)^d
 \le\left(\frac{16D}{d}\right)^d .
\]
\end{theorem}

For example, Theorem~\ref{thm:mixedbounds} applies to the higher spectral gaps $\lambda_k-\lambda_n$ and $\lambda_1-\lambda_{n-k+1}$ with $(r,s)=(k,1)$ and $(1,k)$, respectively.

\begin{theorem}[Asymptotic part bound for indices of one sign]\label{thm:purebounds}
Let $K$ be a nonempty finite set of indices and put $k=\max K$.
For $(I,J)=(K,\varnothing)$ or $(\varnothing,K)$,
\[
   \max\{M_{I,J},M^\pm_{I,J}\}
   \le \exp\!\bigl((1+o(1))\sqrt{k\log k}\bigr)
\]
as $k\to\infty$, uniformly over $K$.
\end{theorem}

Section~\ref{sec:puresigns} gives explicit bounds for each $k$. Table~\ref{tab:pure} lists the bounds for $1\le k\le4$. Theorem~\ref{thm:small-prefix} determines the sharp counts for all five full prefixes with $1\le r+s\le2$.

For the projection constant $c_k$, let $\lambda(k,n)$ denote the maximal relative projection constant of a $k$-dimensional subspace of $\ell_\infty^n$. Let $n_k$ be the least integer $n\ge k$ such that $\lambda(k,N)=c_k$ for all $N\ge n$.

\begin{corollary}[Stabilization of projection constants]\label{cor:projection}
For every $k\ge1$ we have $n_k\le U_k$, where $U_k$ is defined in Section~\ref{sec:puresigns}. In particular, $c_k=\lambda(k,U_k)$ and
\[
 \limsup_{k\to\infty}\frac{\log n_k}{\sqrt{k\log k}}\le1.
\]
\end{corollary}

Kumar, Mohar, Mojallal and Pragada~\cite[Theorem~1.3]{KMMP} proved $n_k\le N_k=2^k\binom{k+1}{2}$. The orthant bound in Section~\ref{sec:puresigns} gives $U_k\le N_k/2$ for every $k$. The new cap bound gives $\log U_k\sim\sqrt{k\log k}$, while $\log N_k=k\log 2+2\log k+O(1)$. In dimension four, the cap of angular radius $\pi/4$ gives $n_4\le55$, compared with $N_4=160$. Whether $n_k=O(k^2)$ holds in general is the question posed in~\cite[Problem~1.4]{KMMP}.

\begin{corollary}[Semialgebraic optimization]\label{cor:introalg}
Let $h$ satisfy the hypotheses of Theorem~\ref{thm:main} and agree on $F$ with a function semialgebraic over a subfield $K\subseteq\RR$. The maximum is algebraic over $K$, and the set of all maximizing tuples is semialgebraic over $K$. For input given by polynomial conditions with real algebraic coefficients, one can compute the maximum, a description of the entire argmax, and one maximizing template with real algebraic part sizes in finite time.
\end{corollary}

Section~\ref{sec:prelim} gives the spectral and reweighting lemmas. Sections~\ref{sec:first} and~\ref{sec:structure} establish finite realization and force the block values to be endpoints. Section~\ref{sec:geometry} proves the mixed and pure-sign bounds, transfers signed realizations to ordinary graphons, and applies these results to projection constants. Section~\ref{sec:algebra} proves the semialgebraic optimization corollary. Section~\ref{sec:finite-graphs} gives error bounds for finite graphs and limits for homogeneous objectives.

\section{Graphons, spectral order and reweighting}\label{sec:prelim}
An ordinary \emph{graphon} is a measurable symmetric function $W:[0,1]^2\to[0,1]$. A \emph{signed graphon} is defined in the same way with range $[-1,1]$. Lov\'asz used signed kernels to study subgraph densities~\cite{LovaszSigned}. We use Lebesgue measure and identify functions that agree almost everywhere. Write $[\ell,1]$ for the range in either model, with $\ell=0$ or $\ell=-1$. A \emph{step graphon} on $m$ parts has a measurable partition $A_1,\ldots,A_m$ of $[0,1]$ with masses $p_i=|A_i|>0$ and a symmetric matrix $B=(B_{ij})$ such that $W=B_{ij}$ almost everywhere on $A_i\times A_j$. The masses may be unequal, and the diagonal blocks may take any value in $[\ell,1]$. We also call the parts of a fixed realization its \emph{types}. Its \emph{order} is the number of parts.

The integral operator $T_Wf(x)=\int_0^1 W(x,y)f(y)\,dy$ is compact and self-adjoint on real $L^2[0,1]$. Write $\mu_i(W)$ for its $i$th positive eigenvalue in nonincreasing order, counting multiplicity, and put $\mu_i(W)=0$ if there are fewer than $i$ positive eigenvalues. Set $\nu_j(W)=\mu_j(-W)$. We write $[k]=\{1,\ldots,k\}$, $[0]=\varnothing$, and $\pi_{r,s}=\pi_{[r],[s]}$ for the full-prefix tuple.

\begin{minmaxtheorem}
Let $T$ be a compact self-adjoint operator on the real Hilbert space $\mathcal H=L^2[0,1]$. For $u\ne0$ write $R_T(u)=\langle u,Tu\rangle/\|u\|_2^2$. With the same zero-padding convention, the $k$th positive eigenvalue of $T$ satisfies
\[
 \mu_k(T)=
 \sup_{\substack{S\subset\mathcal H\\ \dim S=k}}
       \ \inf_{0\ne u\in S}R_T(u)
  =\inf_{\substack{L\subset\mathcal H\\ \dim L=k-1}}
       \ \sup_{0\ne u\in L^\perp}R_T(u)
 \qquad(k\ge1).
\]
Applying the formula to $-T_W$ gives the corresponding formula for the least eigenvalues,
\[
 -\nu_k(W)=
 \inf_{\dim S=k}\ \sup_{0\ne u\in S}R_{T_W}(u)
  =\sup_{\dim L=k-1}\ \inf_{0\ne u\in L^\perp}R_{T_W}(u).
\]
\end{minmaxtheorem}
\begin{proof}
We give the Courant--Fischer argument~\cite[Theorem~4.22]{Borthwick} with our zero-padding convention. For every $S,L$ of the indicated dimensions, $S\cap L^\perp$ contains a nonzero vector. Its Rayleigh quotient lies between the infimum on $S$ and the supremum on $L^\perp$, so the first variational expression is at most the second.

If $\mu_k(T)>0$, take orthonormal eigenvectors $e_1,\ldots,e_k$ for the first $k$ positive eigenvalues. On $S=\operatorname{span}(e_1,\ldots,e_k)$ every Rayleigh quotient is at least $\mu_k(T)$. For $L=\operatorname{span}(e_1,\ldots,e_{k-1})$, the spectral theorem gives $R_T(u)\le\mu_k(T)$ on $L^\perp$. This proves both equalities, including at a repeated eigenvalue.

Otherwise choose $L$ of dimension $k-1$ containing every positive eigenspace. The supremum on $L^\perp$ is at most zero. For the reverse bound, fix $\varepsilon>0$. The eigenspaces with $|\lambda|>\varepsilon$ have finite total dimension by compactness. Their orthogonal complement contains a $k$-dimensional space $S$ on which $|R_T(u)|\le\varepsilon$. Letting $\varepsilon\downarrow0$ proves that both variational expressions equal zero.
\end{proof}

\begin{lemma}[Compact spectral images]\label{lem:compact}
Both feasible sets are compact. A step graphon and its weighted quotient
\[
       Q(B,p)=\diag(\sqrt{p_i})\,B\,\diag(\sqrt{p_i})
\]
have the same nonzero eigenvalues, counting multiplicity. The spectral tuples of step graphons on at most $m$ parts form a compact set, also when the block values are restricted to $\{\ell,1\}$.
\end{lemma}
\begin{proof}
For the positive-mass parts the functions $\mathbf1_{A_i}/\sqrt{p_i}$ are orthonormal. On their span $T_W$ has the corresponding weighted quotient as its matrix, and it vanishes on the orthogonal complement. To represent kernels on at most $m$ parts, let $p$ range over the closed simplex. Each zero mass appends a zero row and column to the quotient. The eigenvalues of $Q(B,p)$ vary continuously with $B,p$ by min--max, as do their positive and negative magnitudes padded by zeros. Both the simplex and the allowed sets of symmetric block matrices are compact.

For the full feasible sets, ordinary graphons form a compact space in cut distance after identifying graphons at distance zero~\cite[Chapters 9 and 11]{Lovasz}. The map $W\mapsto(1+W)/2$ gives the same compactness for signed graphons. After aligning representatives, convergence in cut norm implies convergence in operator norm for these uniformly bounded kernels~\cite[Lemma E.6]{Janson}. Min--max then gives continuity of every selected eigenvalue. See also~\cite[Theorem 6.7]{BCLSV2}.
\end{proof}

\begin{definition}\label{def:derivative}
Put $m=|I|+|J|$. For $x,y\in\RR^m$, write $y\ge x$ if $y_i\ge x_i$ for all $i$. A point $x\in F$ is \emph{locally Pareto-maximal} if $B_\varepsilon(x)\cap\{y\in F:y\ge x\}=\{x\}$ for some $\varepsilon>0$. A function $h:F\to\RR$ admits a \emph{positive first-order expansion relative to $F$} if for each $x\in F$ there is $g_x\in(0,\infty)^m$ such that
\[
 h(y)=h(x)+g_x\cdot(y-x)+o(\|y-x\|_2)\quad(y\to x,\ y\in F).
\]
\end{definition}

\begin{lemma}[Localization and completion]\label{lem:local}
Every local maximizer on $F$ of a function admitting a positive first-order expansion relative to $F$ is locally Pareto-maximal. Every locally Pareto-maximal tuple of selected coordinates is the projection of a locally Pareto-maximal full-prefix tuple.
\end{lemma}
\begin{proof}
For $y\ge x$, we have $g_x\cdot(y-x)\ge(\min_i(g_x)_i)\|y-x\|_2$. Thus $h(y)>h(x)$ for every sufficiently close $y\in F$ with $y\ge x$ and $y\ne x$, proving the first assertion.

For the second, maximize the sum of the omitted coordinates on the compact fiber above $x$. If a nearby prefix tuple dominates this maximizing completion, its projection dominates $x$ and hence equals $x$. It lies in the same fiber, where any strict increase in an omitted coordinate would increase the sum.
\end{proof}

\begin{definition}[Test functions and compressions]\label{def:tests}
For $T=T_W$ or $T=-T_W$, a \emph{test function} is a nonzero real $u\in L^2[0,1]$ used to evaluate $R_T(u)$. A \emph{test frame} is a finite linearly independent family $u_1,\ldots,u_a$. Its Gram matrix $G$ and form matrix $C$ have entries
\[
     G_{ij}=\langle u_i,u_j\rangle,\qquad C_{ij}=\langle u_i,Tu_j\rangle .
\]
Orthonormalizing the frame by $G^{-1/2}$ gives the compression matrix $G^{-1/2}CG^{-1/2}$. For an orthonormal frame this is $C$.
\end{definition}

\begin{lemma}[Test spaces and equality]\label{lem:rigid}
Let $f_1,\ldots,f_a$ be orthonormal tests for $T_W$ and $g_1,\ldots,g_b$ orthonormal tests for $-T_W$. Suppose their compression matrices satisfy
\[
 \bigl(\langle f_i,T_W f_j\rangle\bigr)_{i,j=1}^{a}
       \succeq\diag(\alpha_1,\ldots,\alpha_a),\qquad
 \bigl(\langle g_i,-T_W g_j\rangle\bigr)_{i,j=1}^{b}
       \succeq\diag(\beta_1,\ldots,\beta_b),
\]
where $\succeq$ denotes positive semidefinite order and the targets in each list are positive and nonincreasing. An empty list imposes no condition. Then $\mu_i(W)\ge\alpha_i$ for $1\le i\le a$ and $\nu_j(W)\ge\beta_j$ for $1\le j\le b$. If
\[
 \sum_{i=1}^a\mu_i(W)+\sum_{j=1}^b\nu_j(W)
 =\sum_{i=1}^a\alpha_i+\sum_{j=1}^b\beta_j,
\]
then $T_W f_i=\alpha_i f_i$ for every $i$ and $T_W g_j=-\beta_j g_j$ for every $j$. In particular, both test spaces are invariant and both compressions equal their target matrices.
\end{lemma}
\begin{proof}
Treat either frame as $u_1,\ldots,u_m$ for the corresponding operator $T$, with compression $C$ and targets $d_1\ge\cdots\ge d_m>0$. For a unit vector $u=\sum_{i=1}^k c_i u_i$, extend $c$ by zeros to length $m$. Since $\sum_i c_i^2=1$,
\[
 R_T(u)=c^{\mathsf T}Cc\ge\sum_{i=1}^k d_i c_i^2\ge d_k.
\]
Min--max on $\operatorname{span}(u_1,\ldots,u_k)$ gives $\mu_k(T)\ge d_k$. Under the stated sum equality, every coordinate inequality for the two frames is an equality.

We recover the eigenfunction equations by induction, as in the equality case of Fan's trace principle~\cite[Theorem~1]{Fan}. Suppose $Tu_i=d_i u_i$ for $i<k$. The orthogonal complement of these $k-1$ vectors is invariant. Its largest eigenvalue is $d_k=\mu_k(T)$, since the removed directions account for exactly the first $k-1$ eigenvalues, counting multiplicity. On the complement the operator $A=d_kI-T$ is therefore positive semidefinite. The inequality $C_{kk}\ge d_k$ gives
\[
 0\le \|A^{1/2}u_k\|^2=d_k-C_{kk}\le0,
\]
so $Tu_k=d_k u_k$. Applying the induction to $T_W$ and $-T_W$ proves the assertion.
\end{proof}

Only orthonormality within each frame is required. In particular, when changing part masses we may let the inner products between the two frames vary. For a step graphon, every eigenfunction of $T_W$ with nonzero eigenvalue is constant on each part. If $v(i)$ is its value on $A_i$ and $\lambda_v$ its signed eigenvalue, the block matrix $B=(B_{ij})$ and masses $p_j=|A_j|$ satisfy
\begin{equation}\label{eq:eig}
       \sum_j B_{ij}p_jv(j)=\lambda_v v(i).
\end{equation}

\begin{lemma}[Reweighting identity]\label{lem:weights}
Let $v,w$ be part-constant eigenfunctions of $T_W$ at masses $p_i>0$, with signed eigenvalues $\lambda_v,\lambda_w$. Change the masses to $p_i'=p_i+t\eta_i\ge0$, where $\sum_i\eta_i=0$, and retain the old test values. Their Gram entry changes by $t\sum_i\eta_i v(i)w(i)$. With $B$ fixed, the change in their unnormalized form entry is
\begin{equation}\label{eq:mass}
 t(\lambda_v+\lambda_w)\sum_i\eta_i v(i)w(i)
       +t^2\sum_{i,j}B_{ij}\eta_i\eta_j v(i)w(j).
\end{equation}
Suppose $\eta_i=0$ outside a set $C$ and $B_{ij}=e$ for distinct $i,j\in C$, where $e\in\{\ell,1\}$. For $i\in C$, replace $c_i=B_{ii}$ by
\begin{equation}\label{eq:corr}
       c_i'=c_i+(e-c_i)\frac{t^2\eta_i^2}{(p_i+t\eta_i)^2}.
\end{equation}
For sufficiently small $|t|$ the modified values lie in $[\ell,1]$, and the quadratic term in~\eqref{eq:mass} becomes
\begin{equation}\label{eq:rankone}
       e t^2\Big(\sum_i\eta_i v(i)\Big)\Big(\sum_i\eta_i w(i)\Big).
\end{equation}
\end{lemma}
\begin{proof}
Write $v_i=v(i)$ and $w_i=w(i)$. Subtracting the old Gram entry from the new one gives $tM$ with $M=\sum_i\eta_i v_iw_i$. The form at masses $p$ is
\[
 C_{B,p}(v,w)=\sum_{i,j}p_i p_j B_{ij}v_iw_j .
\]
Expanding the two mass factors and using symmetry of $B$ gives
\begin{align*}
 C_{B,p'}(v,w)-C_{B,p}(v,w)
 &=t\sum_i\eta_i v_i\sum_j B_{ij}p_jw_j
   +t\sum_j\eta_j w_j\sum_i B_{ji}p_iv_i \\
 &\quad +t^2\sum_{i,j} B_{ij}\eta_i\eta_j v_iw_j .
\end{align*}
By~\eqref{eq:eig} at the original masses, the inner sums are $\lambda_w w_i$ and $\lambda_v v_j$. Thus the linear term is $t(\lambda_v+\lambda_w)M$, proving~\eqref{eq:mass}.

Under the hypotheses on $C$, the quadratic coefficient can be written as
\[
 e\Bigl(\sum_{i\in C}\eta_i v_i\Bigr)\Bigl(\sum_{j\in C}\eta_j w_j\Bigr)
    +\sum_{i\in C}(c_i-e)\eta_i^2 v_iw_i .
\]
At the new masses, changing $c_i$ to $c_i'$ adds $(p_i')^2(c_i'-c_i)v_iw_i=(e-c_i)t^2\eta_i^2v_iw_i$ to the form. These corrections cancel the diagonal sum and leave~\eqref{eq:rankone}.

For $|t\eta_i|<p_i/2$ we have $p_i'>|t\eta_i|$. Hence $\theta_i=(t\eta_i/p_i')^2$ lies in $[0,1)$ and $c_i'=(1-\theta_i)c_i+\theta_i e$ lies in $[\ell,1]$. It lies strictly between $c_i$ and $e$ whenever $c_i\ne e$ and $t\eta_i\ne0$.
\end{proof}

For a frame $u_1,\ldots,u_a$ of part-constant eigenfunctions, suppose $\sum_i\eta_i u_h(i)u_j(i)=0$ for every $h,j$. The Gram matrix stays fixed and all linear terms in~\eqref{eq:mass} vanish. Under the common off-diagonal hypothesis, put $z_h=\sum_i\eta_i u_h(i)$. After reweighting the masses and correcting the diagonals, the net change in the form matrix is $et^2zz^{\mathsf T}$ for $T_W$ and $-et^2zz^{\mathsf T}$ for $-T_W$.

\section{From an arbitrary kernel to a finite realization}\label{sec:first}
In this section $F$ denotes the feasible set of full-prefix tuples $\pi_{r,s}$ in the chosen model. Fix a graphon $W$ in that model and write $x=\pi_{r,s}(W)$. Partition $[0,1]$ into $2^n$ equal dyadic intervals and let $W_n$ equal the average of $W$ on each rectangle of the resulting partition of $[0,1]^2$. Write
\[
 z_n=\pi_{r,s}(W_n)
    =\bigl(\mu_1(W_n),\ldots,\mu_r(W_n),\nu_1(W_n),\ldots,\nu_s(W_n)\bigr).
\]
Then $z_n\to x$. Lemma~\ref{lem:precount} applies to any finite step kernel. Taking $V=W_n$, $N=2^n$ and $z=z_n$ gives a kernel of uniformly bounded order with tuple $y_n\ge z_n$. To bound its order, we fix the test compressions and move to a vertex of the polytope of block values. Few blocks then have interior values. Varying the masses bounds the size of a set of parts with a common off-diagonal value, and Ramsey's theorem bounds the total number of parts.

The tuples $z_n$ and $y_n$ lie in the same connected component of $\{y\in F:y\ge z_n\}$. If the limit $x$ is locally Pareto-maximal, Proposition~\ref{prop:finite} shows that this component eventually lies in every neighborhood of $x$. Hence $y_n\to x$, and compactness gives an exact finite realization of $x$.

\begin{lemma}[Bounded reduction in a component]\label{lem:precount}
Fix $r,s$ as in~\eqref{eq:indices}. Let $V$ be any $N$-part kernel and put $z=\pi_{r,s}(V)$. In the parameter space of kernels on at most $N$ parts, let $K$ be the connected component of $\{\pi_{r,s}\ge z\}$ containing the chosen representative of $V$. This component contains a kernel of order at most
\[
       M_0=2D+R(H+1,H+1)-1,\qquad H=1+2D+r+s .
\]
\end{lemma}
\begin{proof}
Represent a kernel on at most $N$ parts by its labeled masses $p_i$ in the closed simplex and its $N(N+1)/2$ block values $B_{ij}$, $i\le j$, in $[\ell,1]$. Zero masses pad a shorter list, and values on blocks incident with them are immaterial. Conversely, intervals of lengths $p_i$ and the corresponding block values give a step kernel. By Lemma~\ref{lem:compact}, the tuple depends continuously on these parameters. Thus $\{\pi_{r,s}\ge z\}$ and its component $K$ are compact. If $z=0$, the whole parameter space satisfies the inequality and is connected, so $K$ contains a one-part kernel. Assume $z\ne0$.

\emph{Choice of the tests.}
On $K$, maximize the sum $S$ of all coordinates of $\pi_{r,s}$. Choose a maximizer $W_*$ with the fewest positive masses, say $m$. In what follows, we vary only these $m$ masses and the blocks between them. Let $\alpha_1,\ldots,\alpha_a$ and $\beta_1,\ldots,\beta_b$ be the positive magnitudes in the two prefixes of $W_*$, in decreasing order. Since $\pi_{r,s}(W_*)\ge z\ne0$, at least one list is nonempty. Choose orthonormal eigenfunctions $f_i$ of $T_{W_*}$ with eigenvalues $\alpha_i$, and $g_j$ of $-T_{W_*}$ with eigenvalues $\beta_j$. These tests are constant on each part. We keep their values on the labeled parts throughout the proof.

Suppose a continuous deformation starting at $W_*$ preserves the within-frame Gram matrices and both compression matrices. Since the Gram matrices are identities and the compressions are diagonal with entries $\alpha_i$ and $\beta_j$, Lemma~\ref{lem:rigid} shows that every tested magnitude is at least its value at $W_*$. The other coordinates of $\pi_{r,s}(W_*)$ are zero, so the path lies in $\{\pi_{r,s}\ge z\}$ and hence in $K$. No coordinate can increase because their sum already attains its maximum. The equality case of Lemma~\ref{lem:rigid} now shows that every test remains an eigenfunction with its original eigenvalue. This observation also applies when several such paths are concatenated.

Every positive-mass part has a nonzero value of some test. Otherwise let all tests vanish on part $h$, decrease its mass by $t\in(0,p_h)$ and multiply each other mass by $c=1+t/(1-p_h)$. The denominator is positive since at least one test has norm one. The new masses sum to one. Both Gram matrices are multiplied by $c$, and both unnormalized form matrices by $c^2$, since every term involving $h$ vanishes. Dividing each test by $\sqrt c$ therefore gives orthonormal frames whose compression matrices are $c\diag(\alpha_1,\ldots,\alpha_a)$ and $c\diag(\beta_1,\ldots,\beta_b)$. By min--max the resulting path stays in $K$ and its coordinate sum is at least $cS(W_*)>S(W_*)$ for $t>0$, a contradiction.

\emph{Reduction to endpoint block values on most parts.}
Keep the masses fixed. The two symmetric compression matrices have
\[
 q=\binom{a+1}{2}+\binom{b+1}{2}
\]
upper-triangular entries in total. For fixed tests $v,w$ and fixed masses, a form entry is, up to the sign of the operator,
\[
 \sum_i p_i^2 v(i)w(i)B_{ii}
 +\sum_{i<j}p_i p_j\bigl(v(i)w(j)+v(j)w(i)\bigr)B_{ij}.
\]
Fixing the compressions therefore cuts out a nonempty polytope in the box of block values by at most $q$ linear equations. Move along a segment to a vertex. The masses fix the Gram matrices, so the preceding path argument preserves the tuple and all test eigenfunction equations. At this vertex at most $q$ unordered block values are interior (strictly between $\ell$ and $1$). Otherwise the $q$ homogeneous equations would admit a nonzero variation on the interior entries, feasible in both directions, contradicting extremality of the vertex. Set aside all parts incident with an interior entry. There are at most $2q$ such parts.

We shall also need a bound on interior \emph{diagonal} entries after the masses have changed. At any point reached with positive masses by preserving the Gram matrices and compressions, at most $q$ diagonals can be interior. Indeed, changes to more than $q$ such diagonals admit a nonzero variation $\delta$ preserving the $q$ form entries. A short segment in this direction keeps the masses and Gram matrices fixed. For some $i$ with $\delta_i\ne0$, choose a test $v$ with $v(i)\ne0$. It satisfies the same eigenfunction equation at both ends, yet changing diagonal $i$ changes $(T_Wv)(i)$ by $p_i\delta_i v(i)\ne0$. This contradiction proves the bound.

\emph{Size of a set with a common off-diagonal value.}
Let $C$ be any set of remaining parts for which $B_{ij}=e$ whenever $i,j\in C$ and $i\ne j$, where $e\in\{\ell,1\}$. On $C$ consider the space $\mathcal N$ of mass changes $\eta=(\eta_i)_{i\in C}$ satisfying
\[
 \sum_{i\in C}\eta_i=0,\qquad
 \sum_{i\in C}\eta_i v(i)=0\quad\text{for each test }v,\qquad
 \sum_{i\in C}\eta_i v(i)w(i)=0
       \quad\text{for }v,w\text{ in the same frame}.
\]
Here $v,w$ range over the listed test functions. Extend $\eta$ by zero outside $C$. There are at most $h_0=1+a+b+q$ equations, so $\dim \mathcal N\ge |C|-h_0$. The product equations preserve the Gram matrices and cancel the linear terms in~\eqref{eq:mass}. The individual test equations cancel the rank-one term~\eqref{eq:rankone} after the diagonal correction~\eqref{eq:corr}.

Let $U$ consist of the indices $i\in C$ where $B_{ii}\ne e$ and some $\eta\in \mathcal N$ has $\eta_i\ne0$. We can choose a single $\eta\in \mathcal N$ nonzero on every index of $U$, since the coordinate hyperplanes $\eta_i=0$ for $i\in U$ are proper subspaces of $\mathcal N$ and their finite union cannot cover $\mathcal N$. For small $t>0$ the corrected variation~\eqref{eq:corr} then makes every diagonal indexed by $U$ interior, while preserving the tests' Gram and form matrices. The diagonal bound gives $|U|\le q$.

If $|C|>h_0+q$, then $\dim \mathcal N>q$. Imposing the additional $|U|\le q$ equations $\eta_i=0$ on $U$ still leaves a nonzero $\eta\in \mathcal N$. Now every moved diagonal already equals $e$, so no correction is needed. With $B$ fixed, the Gram and form entries stay constant along $p+t\eta$ by~\eqref{eq:mass}--\eqref{eq:rankone}. As $\sum_i\eta_i=0$, some $\eta_i<0$. At $t=\min_{\eta_i<0}p_i/(-\eta_i)$ the polynomial identities for these entries still hold, and at least one mass is zero. This gives a maximizer in $K$ on fewer than $m$ parts. Consequently
\[
             |C|\le h_0+q=1+a+b+2q\le 1+r+s+2D=H .
\]

Finally, color each pair of remaining parts by its block value $\ell$ or $1$. A monochromatic clique is precisely a set $C$ of the kind just bounded. By the definition of $R(H+1,H+1)$, at most $R(H+1,H+1)-1$ parts remain. Restoring the at most $2q$ parts set aside and using $q\le D$ gives
\[
                    m\le 2q+R(H+1,H+1)-1\le M_0 .
\]
\end{proof}

\begin{proposition}[Exact finite realization]\label{prop:finite}
Every locally Pareto-maximal full-prefix tuple in either model is realized by a step kernel with at most $M_0$ parts and block values in $[\ell,1]$, where $M_0$ is given in Lemma~\ref{lem:precount}.
\end{proposition}
\begin{proof}
Let $W$ realize $x$ and take $W_n$ and $z_n$ as above. The dyadic averages $W_n$ converge to $W$ in $L^2$, so $T_{W_n}\to T_W$ in Hilbert--Schmidt norm. Min--max gives $z_n\to x$. By Lemma~\ref{lem:precount} there are connected sets $C_n\subset F_{\ge z_n}:=\{y\in F:y\ge z_n\}$ containing $z_n$ and some $y_n$ realizable on at most $M_0$ parts. Indeed, take the spectral images of the components in that lemma.

Choose $\varepsilon>0$ from local Pareto maximality. For $0<\rho<\varepsilon$, the sphere of radius $\rho$ about $x$ eventually misses $F_{\ge z_n}$. Otherwise compactness of $F$ would give a limit point on the sphere dominating $x$, contrary to our choice of $\varepsilon$. For large $n$, $C_n$ contains $z_n$ inside this sphere and misses the sphere itself. Since $C_n$ is connected, it lies inside the sphere. Thus $y_n\to x$, and the compact spectral image of kernels on at most $M_0$ parts contains $x$ by Lemma~\ref{lem:compact}.
\end{proof}

\section{Endpoint block values and homogeneous sets}\label{sec:structure}
Let $F$ be the full-prefix feasible set in the chosen model and fix a locally Pareto-maximal tuple $x$ in $F$. It is nonzero, since scaling a balanced complete bipartite graphon gives arbitrarily small tuples with $\mu_1,\nu_1>0$. In any finite realization, take orthonormal eigenfunction frames for the $a$ positive magnitudes in the positive prefix and the $b$ positive magnitudes in the negative prefix. Put $q=\binom{a+1}{2}+\binom{b+1}{2}$. Proposition~\ref{prop:finite} guarantees that such a realization exists.

Every continuous spectral path starting at $x$ and dominating $x$ is constant, since $x$ is isolated in $F_{\ge x}$. In particular, if the Gram matrices stay fixed and the two compressions dominate their initial values in semidefinite order, Lemma~\ref{lem:rigid} keeps both the tuple and the test eigenfunction equations fixed. The mass rescaling in Lemma~\ref{lem:precount} again shows that on every positive-mass part at least one test is nonzero. We first determine the block values of \emph{every} finite realization. Minimum order enters only when we count parts.

\begin{lemma}[Endpoint values and moment rank]\label{lem:endpoints}
Every finite step representation of $x$ on positive-mass parts has all block values in $\{\ell,1\}$. On the set of parts, the constant function and the $q$ within-frame product functions span a space of dimension at most $q$.
\end{lemma}
\begin{proof}
\emph{Endpoint values.} Suppose $\ell<B_{ij}<1$, allowing $i=j$. Split $A_i$ into two equal halves and let $h$ take the values $1,-1$ on these halves and zero elsewhere. For small $t$, the symmetric perturbation
\[
 W_t(x,y)=W(x,y)+t\bigl(h(x)\mathbf1_{A_j}(y)+\mathbf1_{A_j}(x)h(y)\bigr)
\]
is admissible, since it changes only the interior block and its transpose. Every old test $v$ is orthogonal to $h$, so
\[
 (T_{W_t}-T_W)v=t\,p_j v(j)h .
\]
The right-hand side is orthogonal to every old test. Hence all compressions are fixed, and the path argument shows that each $v$ still has its original eigenvalue. Taking a test with $v(j)\ne0$ contradicts the displayed identity for $t\ne0$.

\emph{Rank of the moments.} If the $q+1$ moment functions were linearly independent on the parts, the matrix with these functions as rows would have full row rank. We could therefore choose a mass direction $\eta$ satisfying
\[
 \sum_i\eta_i=0,\qquad
 \sum_i\eta_i f_u(i)f_v(i)=\delta_{uv},\qquad
 \sum_i\eta_i g_u(i)g_v(i)=\delta_{uv}
\]
for all pairs in each frame. The first equation preserves total mass, and the others prescribe the changes in the Gram matrices. At $p+t\eta$ each Gram matrix is $(1+t)I$. For either signed compression, with its positive diagonal of magnitudes $\Lambda$, \eqref{eq:mass} gives the unnormalized matrix $\Lambda+2t\Lambda+O(t^2)$. Its Gram normalization is $(1+t)\Lambda+O(t^2)$ in operator norm. For each nonempty frame, $\Lambda$ is positive definite, so the normalized compression strictly dominates $\Lambda$ for small $t>0$. Min--max gives a nearby tuple with strictly larger tested magnitudes, contradicting local Pareto maximality.
\end{proof}

\begin{proposition}[Homogeneous sets]\label{prop:cliques}
Choose a realization of $x$ of minimum order. A set of types whose distinct pairs all have block value $1$ has size at most $q+b$. A set whose distinct pairs have block value $0$ in the ordinary model, or $-1$ in the signed model, has size at most $q$ or $q+a$, respectively.
\end{proposition}
\begin{proof}
For a set $C$ with common off-diagonal value $e$, preserve total mass and both Gram matrices along a variation supported on $C$. These conditions have rank at most $q$ by Lemma~\ref{lem:endpoints}. If $e=1$, also annihilate the $b$ first moments $\sum_i\eta_i g_j(i)$. If $e=-1$, annihilate the $a$ first moments for the positive tests. No additional moments are needed for $e=0$. Beyond the asserted size there exists a nonzero direction. By \eqref{eq:corr}--\eqref{eq:rankone} both signed compressions weakly increase. If this direction moves a part with $B_{ii}\ne e$, a small step gives an interior diagonal block in a finite representative of $x$, contradicting Lemma~\ref{lem:endpoints}. Otherwise keep $B$ fixed and continue to the first zero mass, contradicting minimum order.
\end{proof}

For an ordinary graphon, draw an edge between parts $i$ and $j$ when $B_{ij}=1$. Proposition~\ref{prop:cliques} bounds every independent set by $q$ and every clique by $q+b$. Hence the number of parts satisfies $m<R(q+1,q+b+1)$. Since $q\le D$ and $b\le s$, it follows that $m\le R(D+1,D+s+1)-1$.

For a signed graphon, \emph{switching} with a measurable function $e:[0,1]\to\{-1,1\}$ replaces $W(x,y)$ by $e(x)W(x,y)e(y)$. This extends the switching operation on signed graphs~\cite{Zaslavsky}. Multiplication by $e$ conjugates the two operators unitarily. Switching a union of parts thus preserves both the tuple and minimum order. Choose one type as pivot and switch other types to make all pivot cross entries positive. Any positive clique among the remaining types extends by the pivot. A negative clique also extends after switching the pivot alone. Thus on the remaining $m-1$ types the positive and negative clique sizes are at most $q+b-1$ and $q+a-1$, respectively. Coloring the remaining pairs by sign gives $m-1<R(q+a,q+b)$. For mixed indices, $q\le D$, $a\le r$ and $b\le s$ give $m\le R(D+r,D+s)$.

By Lemma~\ref{lem:local}, every locally Pareto-maximal tuple in $F_{I,J}$ or $F^\pm_{I,J}$ extends to a locally Pareto-maximal full-prefix tuple in the same model. A realization of the extension realizes the selected coordinates as well. The preceding bounds therefore give $M_{I,J},M^\pm_{I,J}<\infty$. The first assertion of that lemma applies to every local maximizer of $h$ on $F$, completing the proof of Theorem~\ref{thm:main}.

For $r=s=1$, these Ramsey arguments give $R(3,4)-1=8$ parts in the ordinary model and $R(3,3)=6$ in the signed model~\cite{GG}. For sufficiently large $d=r+s$, the explicit bound $(16D/d)^d$ from Theorem~\ref{thm:mixedbounds} is smaller than both mixed-index Ramsey bounds. Indeed, each Ramsey bound is at least $R(D,D)-1=2^{\Omega(D)}$, and $D\ge d^2/4$.

\begin{corollary}[Domination]\label{cor:domination}
Each feasible tuple $x$ is dominated by the tuple of a step graphon with the prescribed endpoint values on at most $M_{I,J}$ parts in the ordinary model or $M^\pm_{I,J}$ parts in the signed model. Consequently a continuous objective which is nondecreasing on coordinatewise comparable feasible pairs has at least one maximizer of this form.
\end{corollary}
\begin{proof}
Maximize the sum of coordinates on the compact slice $F_{\ge x}$. The resulting tuple is globally Pareto-maximal in $F$, so the reduction applies. Starting this construction at a maximizer gives the assertion for nondecreasing objectives.
\end{proof}

\begin{lemma}[Strict sign representation]\label{lem:sign}
Fix a finite realization of a locally Pareto-maximal full-prefix tuple on parts of positive mass. Choose the two orthonormal eigenfunction frames as above and let $f(i)$ and $g(i)$ be their respective column vectors of values on part $i$. There are positive definite matrices $P,Q$ on the respective frame spaces, omitting an empty frame, such that $B_{ij}$ is the upper endpoint exactly when
\begin{equation}\label{eq:sign}
   f(i)^{\mathsf T}P f(j)-g(i)^{\mathsf T}Q g(j)>0 .
\end{equation}
The expression is strictly negative at every lower endpoint, including diagonal blocks.
\end{lemma}
\begin{proof}
\emph{Varying one block.}
Fix the positive part masses $p_i$ and the two orthonormal eigenfunction frames of the given realization. Write $u_i=f(i)$ and $v_i=g(i)$ for their values on part $i$. Denote by $C(B)=(C_+(B),C_-(B))$ the compressions of $T_W$ and $-T_W$ to these fixed frames. Summing over the ordered pairs of parts gives
\[
 C_+(B)=\sum_{i,j}p_ip_j B_{ij}u_i u_j^{\mathsf T},
 \qquad
 C_-(B)=-\sum_{i,j}p_ip_j B_{ij}v_i v_j^{\mathsf T}.
\]
For $i\le j$, let $L_{ij}$ be the coefficient of the unordered block variable $B_{ij}$ in this pair of matrices. Changing that variable by $t$ changes $C(B)$ by exactly $tL_{ij}$. When $i<j$, the two rectangles $A_i\times A_j$ and $A_j\times A_i$ contribute
\[
 L_{ij}=p_ip_j\bigl(u_i u_j^{\mathsf T}+u_j u_i^{\mathsf T},
                    -(v_i v_j^{\mathsf T}+v_j v_i^{\mathsf T})\bigr).
\]
A diagonal block occurs once, so $L_{ii}=p_i^2(u_i u_i^{\mathsf T},-v_i v_i^{\mathsf T})$. Throughout, an empty frame contributes no matrix.

\emph{Inward changes and local maximality.}
By Lemma~\ref{lem:endpoints}, each block value is an endpoint. Put $\sigma_{ij}=1$ when $B_{ij}=1$ and $\sigma_{ij}=-1$ when $B_{ij}=\ell$. Moving an upper block inward decreases its value, while moving a lower block inward increases it. Thus the compression change per unit of inward movement is $-\sigma_{ij}L_{ij}$.

Let $H$ be the convex hull of these inward changes, and let $K$ be the cone of pairs of positive semidefinite matrices on the two frame spaces. Suppose $H$ met $K$. Then some coefficients $\alpha_{ij}\ge0$ with $\sum_{i\le j}\alpha_{ij}=1$ would satisfy
\[
 Y=\sum_{i\le j}\alpha_{ij}(-\sigma_{ij}L_{ij})\in K .
\]
Set $B_{ij}(t)=B_{ji}(t)=B_{ij}-t\sigma_{ij}\alpha_{ij}$ for $i\le j$. For $0<t<1-\ell$ these block values are admissible, and every block with $\alpha_{ij}>0$ is strictly interior. Since the compressions are linear in the block values, $C(B(t))=C(B)+tY$. Both compressions therefore dominate their initial diagonal matrices in semidefinite order. Lemma~\ref{lem:rigid} gives at least the original value for every tested eigenvalue magnitude, and coordinates originally equal to zero are already bounded below by zero. The perturbed tuple thus dominates $x$. It tends to $x$ as $t\downarrow0$, so local Pareto maximality forces it to equal $x$ for all sufficiently small $t$. This gives a finite realization of $x$ with an interior block, contradicting Lemma~\ref{lem:endpoints}. This argument also rules out $Y=0$, so $H$ is disjoint from the whole closed cone $K$.

\emph{One pair of matrices for all blocks.}
Use the trace pairing $\langle(P,Q),(U,V)\rangle=\tr(PU)+\tr(QV)$. The compact convex set $H$ and the closed convex cone $K$ are disjoint. The strict separation theorem gives a pair of symmetric matrices $(P_0,Q_0)$ whose pairing is strictly smaller on $H$ than on $K$. This pairing is nonnegative throughout $K$, since a negative value could be made arbitrarily negative by scaling within $K$. Its minimum there is zero. Testing it against rank-one positive semidefinite matrices in each component gives $P_0,Q_0\succeq0$. Its value at each inward change is strictly negative, hence
\[
 \sigma_{ij}\langle(P_0,Q_0),L_{ij}\rangle>0\qquad(i\le j).
\]
There are finitely many strict inequalities. Adding a sufficiently small $\varepsilon>0$ times the identity to each nonempty component gives positive definite $P,Q$ preserving all of them. The formulas for $L_{ij}$ now give
\[
 \langle(P,Q),L_{ij}\rangle
  =(2-\mathbf1_{i=j})p_i p_j
       \bigl(f(i)^{\mathsf T}P f(j)-g(i)^{\mathsf T}Q g(j)\bigr).
\]
The prefactor is positive, so the expression in~\eqref{eq:sign} has sign $\sigma_{ij}$ for every block, including $i=j$.
\end{proof}
We call the vectors $z_i=(P^{1/2}f(i),Q^{1/2}g(i))$ the feature vectors of this representation. They are nonzero by the strict diagonal signs. Thus the signs are those of a symmetric bilinear form of signature $(a,b)$, and we may embed these vectors in $\RR^{r+s}$ by padding with zeros.

\Needspace{11\baselineskip}

\section{Geometric bounds and small index sets}\label{sec:geometry}
Lemma~\ref{lem:sign} assigns a feature vector to each part of a minimum-order realization. For mixed indices we partition these vectors recursively, find homogeneous sets among the resulting groups, and vary their masses simultaneously. For indices of one sign, the vectors lie in Euclidean space, where counting nonacute pairs in a spherical cap gives a sharper bound. We then transfer maximizing eigenvalue tuples between the two models and apply the transfer to spectral sums and projection constants.

\subsection{General mixed indices}

\begin{lemma}[Two sets with a common cross sign]\label{lem:homogeneous-pair}
Let $x_1,\ldots,x_n$ be points in an affine space of dimension $d-1$, with affine functionals $L_1,\ldots,L_n$ such that $L_i(x_j)\ne0$ for all $i,j$. If $n\ge2^d$, there are disjoint index sets $U,V$, each of size $\lfloor n/2^d\rfloor$, such that $L_i(x_j)$ has the same sign for every $i\in U$ and $j\in V$.
\end{lemma}
\begin{proof}
We use the partition argument of Alon, Pach, Pinchasi, Radoi\v{c}i\'c and Sharir~\cite[Theorem 1.3]{APP}. Around each $x_j$ take a ball on which every $L_i$ has the same sign as at $x_j$. Put mass $1/n$ uniformly on each indexed ball and sum these measures. The resulting probability measure assigns zero mass to every affine hyperplane. By the Yao--Yao partition theorem~\cite{YaoYao}, in the form of Lehec~\cite[Theorem~3]{Lehec}, there are $c=2^{d-1}$ convex regions of mass $1/c$ such that every affine hyperplane misses the interior of at least one region.

Assign each $L_i$ to a region whose interior misses its zero set and record its sign there. A constant functional may be assigned to any region. One region and sign occur for at least $h=\lfloor n/(2c)\rfloor$ indices. Choose $h$ of them for $U$. The interior of that region meets at least $\lceil n/c\rceil$ indexed balls, since its boundary has measure zero and each ball contributes at most $1/n$. At least $h$ of those balls have indices outside $U$. Choose their indices for $V$, trimming to size $h$. Every $L_i$ with $i\in U$ has the recorded sign throughout each of these balls.
\end{proof}

\begin{proposition}[Simultaneous mass variation on homogeneous sets]\label{prop:hierarchical-mixed}
Suppose $r,s\ge1$. Write $d=r+s$, $k=\max(r,s)$ and $D=\binom{r+1}{2}+\binom{s+1}{2}$. Let $t>k$ and $L\ge0$ be integers satisfying
\[
                       2^L(t-k)>D .
\]
In either model, every locally Pareto-maximal tuple with largest selected indices $r,s$ has an endpoint-valued realization on at most $2^{dL}R(t,t)-1$ parts. The minimum of $2^{dL}R(t,t)-1$ over admissible pairs $(L,t)$ is the right-hand side of~\eqref{eq:introhier}. In particular, fewer than $4^k(4D/d)^d$ parts suffice.
\end{proposition}

\begin{proof}
By Lemma~\ref{lem:local}, complete the tuple to a locally Pareto-maximal full prefix and choose a realization of this prefix of minimum order $m$. Let $p_i$ be its positive masses and $B$ its block matrix. Suppose $m\ge 2^{dL}R(t,t)$. In the ordinary model the kernel is nonzero, so we may choose a nonnegative unit eigenfunction for $\mu_1$ as the first positive test. If $\mu_1$ is repeated, we complete the required frame by choosing orthonormal eigenfunctions orthogonal to this first test. By Lemma~\ref{lem:sign}, the sign encoding $B_{ij}$ is the sign of $[z_i,z_j]$, where $[z,z']=\langle z,\diag(I_r,-I_s)z'\rangle$ and the $z_i\in\RR^d$ are the feature vectors.

\emph{Putting the feature vectors in an affine hyperplane.}
Choose a linear functional $\phi$ nonzero on every feature vector in the signed model and switch each part for which $\phi(z_i)<0$. Switching negates the corresponding feature vectors and preserves the spectrum. We use the switched kernel and its eigenfunctions for the rest of the signed-model argument. In the ordinary model, take $\phi$ to be the linear functional giving the value of a nonnegative top eigenfunction. Such a functional exists because the change of coordinates in Lemma~\ref{lem:sign} is invertible on the positive test space. To make all $\phi$-values strictly positive, replace $z_i$ by $z_i+\varepsilon w$ with $\phi(w)>0$. Finiteness and strict separation preserve all pair signs for sufficiently small $\varepsilon>0$. We use this perturbation only to find the homogeneous sets.

In either model, division by the positive $\phi$-value gives points $x_i$ on $\phi=1$ whose affine functionals $L_i(x)=[x_i,x]$ recover the block signs.

\emph{Finding homogeneous sets with constant blocks between them.}
Put $Q=2^d$. In any set of $n\ge Q$ types, Lemma~\ref{lem:homogeneous-pair} gives two disjoint subsets, each of size $\lfloor n/Q\rfloor$, with a common block value between them. Starting with all $m\ge Q^L R(t,t)$ types, apply the lemma at every node to depth $L$. Each node at depth $j$ retains at least $Q^{L-j}R(t,t)$ types, by induction. At each of the $h=2^L$ terminal nodes, Ramsey's theorem gives $t$ types whose off-diagonal blocks all have the same value. Denote the resulting sets by $C_1,\ldots,C_h$. For $j\ne l$, the block value on $C_j\times C_l$ is constant because these two sets descend from opposite sides of an earlier split. Call this value $e_{jl}$ and let $e_{jj}$ denote the common off-diagonal value within $C_j$. The matrix $E=(e_{jl})_{j,l=1}^h$ is symmetric.

\emph{Counting the mass constraints.}
Write $f(i)\in\RR^a$ and $g(i)\in\RR^b$ for the values of the positive and negative test frames on type $i$, so $a\le r$ and $b\le s$. Seek a mass direction $\eta$ supported on $\bigcup_j C_j$. Impose
\[
 \sum_i\eta_i=0,\qquad \sum_i\eta_i f(i)f(i)^{\mathsf T}=0,\qquad
                         \sum_i\eta_i g(i)g(i)^{\mathsf T}=0 .
\]
These equations have rank at most $D$ by Lemma~\ref{lem:endpoints}. Form matrices $F_\eta\in\RR^{a\times h}$ and $G_\eta\in\RR^{b\times h}$ with columns
\[
 (F_\eta)_j=\sum_{i\in C_j}\eta_i f(i),\qquad
 (G_\eta)_j=\sum_{i\in C_j}\eta_i g(i).
\]
We need $F_\eta E F_\eta^{\mathsf T}\succeq0$ and $G_\eta E G_\eta^{\mathsf T}\preceq0$ for the two test frames. To ensure these inequalities, require $F_\eta$ to annihilate the negative eigenspace of $E$ and $G_\eta$ to annihilate its positive eigenspace. If these spaces have dimensions $n_-$ and $n_+$, respectively, this imposes at most $a n_-+b n_+\le kh$ further linear equations. Since $ht>D+kh$, the mass direction can be chosen nonzero.

\emph{Following the mass variation.}
Put $p_i'=p_i+u\eta_i$. The two frame Gram matrices stay fixed, so the linear terms of~\eqref{eq:mass} vanish. For $i\in C_j$, apply the diagonal correction~\eqref{eq:corr} with endpoint $e_{jj}$, namely
\[
 B'_{ii}=B_{ii}+(e_{jj}-B_{ii})\frac{u^2\eta_i^2}{(p_i+u\eta_i)^2}.
\]
For small $|u|$ the corrected entries are admissible. Lemma~\ref{lem:weights} cancels the diagonal discrepancy within each $C_j$. Grouping the remaining terms by $C_j\times C_l$ gives the compression changes
\[
 u^2 F_\eta E F_\eta^{\mathsf T}\succeq0,\qquad
 -u^2 G_\eta E G_\eta^{\mathsf T}\succeq0 .
\]
The resulting spectral path dominates its initial tuple by Lemma~\ref{lem:rigid}, hence is constant by local Pareto maximality. If $B_{ii}\ne e_{jj}$ on a moved part $i\in C_j$, its corrected diagonal is interior for small nonzero $u$, contradicting Lemma~\ref{lem:endpoints}. Thus every moved diagonal already equals $e_{jj}$. With $B$ fixed, the same formulas now hold up to the first zero mass. Such a mass occurs because $\eta\ne0$ and $\sum_i\eta_i=0$. At that endpoint the tuple has a realization with fewer than $m$ parts, a contradiction.

\emph{Optimizing the Ramsey bound.}
At fixed $L$, monotonicity of $R$ makes the least admissible value $t_L=k+1+\lfloor D/2^L\rfloor$ optimal. Once $L=\lfloor\log_2 D\rfloor+1$, we have $t_L=k+1$. Increasing $L$ further only increases the factor $2^{dL}$. This proves~\eqref{eq:introhier}.

\emph{The optimal depth for the binomial estimate.}
Write $C_j=\binom{2j}{j}$, so that $R(t,t)\le C_{t-1}$ by the elementary Ramsey recurrence. At depth $L$ put $n=\lfloor D/2^L\rfloor$. The binomial estimate, before subtracting one, is $2^{dL}C_{k+n}$. Passing to depth $L+1$ replaces $n$ by $\lfloor n/2\rfloor$ and multiplies the first factor by $2^d$. When $n>0$, put $b=k+\lfloor n/2\rfloor$ and $h=\lceil n/2\rceil$. Since $C_j/C_{j-1}=4(1-1/(2j))$,
\[
 2^{2h-1}
 <\frac{C_{b+h}}{C_b}
 =4^h\prod_{j=b+1}^{b+h}\left(1-\frac1{2j}\right)
 <2^{2h}.
\]
For the lower inequality, the product strictly exceeds
$\prod_{j=b+1}^{b+h}(1-1/j)=b/(b+h)\ge1/2$, since $k\ge1$ gives $b\ge h$. Thus increasing the depth improves the binomial estimate exactly when $2\lceil n/2\rceil>d$. Once $n=0$, increasing the depth only increases the estimate. It follows that the unique minimum occurs at the first $L$ with $n\le2\lfloor d/2\rfloor$, equivalently $2^L(2\lfloor d/2\rfloor+1)>D$.

\emph{A uniform explicit bound.}
Since $D\ge d$, we may choose $L=\lceil\log_2(D/d)\rceil$ and put $x=2^Ld/D$, so $1\le x<2$. Using $R(t_L,t_L)\le C_{t_L-1}<4^{t_L-1}$ and $t_L-1\le k+D/2^L$ gives
\[
 m<2^{dL}4^{k+D/2^L}
   =4^k\left(\frac Dd\,x4^{1/x}\right)^d
   \le 4^k\left(\frac{4D}{d}\right)^d .
\]
Indeed, $\log(x4^{1/x})$ has derivative $(x-\log4)/x^2$, so its maximum on $[1,2]$ occurs at an endpoint, and both endpoints give $x4^{1/x}=4$. The uniform bound $(16D/d)^d$ follows from $k\le d$, and the balanced bound $(8D/d)^d$ follows from $k=d/2$. Finally, $D\le d(d+1)/2$ gives $\log\max\{M_{I,J},M^\pm_{I,J}\}\le d\log d+O(d)$ uniformly in $r,s$.
\end{proof}

\subsection{Pure signs}\label{sec:puresigns}

Let $K$ be the nonempty set of selected indices, all of the same sign, and put $k=\max K$ and $q_k=\binom{k+1}{2}$. For a uniformly
distributed unit vector $U=(U_1,\ldots,U_k)$ in $\mathbb R^k$, write
\[
 p_k=\mathbb P\bigl(|U_1|>2^{-1/2}\bigr),\qquad
 \gamma_k=\min\{2^{k-1},p_k^{-1}\}.
\]
Here the sphere in dimension one consists of the two points $-1,1$.

\begin{proposition}\label{prop:pure}
Every locally Pareto-maximal tuple with only positive indices has a step realization in either model on at most
$\lfloor q_k \gamma_k\rfloor$ parts. The same bound holds for locally Pareto-maximal tuples with only negative indices in the signed model. In the ordinary model, every locally Pareto-maximal tuple with only negative indices has a realization on at most $\lfloor(q_k+k)\gamma_k\rfloor$ parts. The block values
belong to $\{0,1\}$ in the ordinary case and to $\{-1,1\}$ in the signed
case. For $k\ge2$ and $c=q_k$ or $q_k+k$ in the respective bounds,
the cap term $\lfloor c/p_k\rfloor$ can be sharpened to
$\lceil c/p_k\rceil-1$.
\end{proposition}

\begin{proof}
By Lemma~\ref{lem:local} it suffices to realize a locally Pareto-maximal full prefix. Choose a realization of minimum order $m$. By Lemma~\ref{lem:sign} its parts have nonzero feature vectors $z_i\in\mathbb R^k$, with zero coordinates appended if necessary. For a positive prefix the upper endpoint occurs exactly when $\langle z_i,z_j\rangle>0$. For a negative prefix of an ordinary graphon it occurs exactly when $\langle z_i,z_j\rangle<0$. Negating a signed graphon interchanges positive and negative prefixes and preserves the number of parts.

\emph{Bounding an acute subfamily.}
Suppose the vectors on $C$ can be oriented by signs $e_i$ to have pairwise positive inner products. Write $e=(e_i)_{i\in C}$ and let $\mathbf1$ be the all-ones column. For a positive prefix the original block matrix on $C$ equals $ee^{\mathsf T}$ in the signed model and $(\mathbf1\mathbf1^{\mathsf T}+ee^{\mathsf T})/2$ in the ordinary model. For an ordinary negative prefix it equals $(\mathbf1\mathbf1^{\mathsf T}-ee^{\mathsf T})/2$.

Write $h(i)$ for the column of test values on part $i$ and consider a mass direction $\eta$ supported on $C$. Preserving total mass and the Gram matrix gives
\[
 \sum_{i\in C}\eta_i=0,\qquad
 \sum_{i\in C}\eta_i h(i)h(i)^{\mathsf T}=0.
\]
These constraints have rank at most $q_k$ by Lemma~\ref{lem:endpoints}. Put $A=[\eta_i h(i)]_{i\in C}$. By~\eqref{eq:mass}, varying the masses by $t\eta$ changes the positive compression by $t^2 A B_C A^{\mathsf T}$, which is positive semidefinite for either positive-prefix block matrix. For an ordinary negative prefix impose also $A\mathbf1=0$, at a cost of at most $k$ equations. The change in the compression of $-T_W$ is then $t^2(Ae)(Ae)^{\mathsf T}/2\succeq0$.

In either case, if $|C|$ exceeds the number of independent constraints, choose a nonzero solution and follow it until a mass vanishes. Along this segment the Gram matrix is fixed and the compression dominates its initial value. Lemma~\ref{lem:rigid} and local Pareto maximality keep the tuple fixed, contradicting minimum order at the endpoint. Thus $|C|\le q_k$ for positive prefixes and $|C|\le q_k+k$ for ordinary negative prefixes.

\emph{Counting the parts.}
Let $c$ be the corresponding bound on $|C|$. Choose orthogonal coordinate axes so that none of the finitely many $z_i$ lies on a coordinate hyperplane. Within each pair of opposite orthants, orient all vectors into the same orthant. Every two then have positive inner product. The $2^{k-1}$ orthant pairs therefore give $m\le 2^{k-1}c$.

For a second estimate, choose a uniform unit vector $U$. Select the parts with $|\langle U,z_i\rangle|>\|z_i\|/\sqrt2$, and orient their vectors toward $U$. Each makes an angle less than $\pi/4$ with $U$, so every two make an angle less than $\pi/2$ with each other. At most $c$ parts are selected for any $U$. By rotational invariance each part is selected with probability $p_k$, hence their expected number is $mp_k\le c$. Combining the two estimates gives $m\le\lfloor c\gamma_k\rfloor$.

For $k\ge2$ finiteness gives the strict inequality needed for the stated rounding. By Lemma~\ref{lem:sign}, among the finitely many vectors $\pm z_i$ no pair is orthogonal. Thus for some $\delta>0$ with $\pi/4+\delta<\pi/2$, none of their pairwise angles lies in $[\pi/2,\pi/2+2\delta]$. Enlarge the cap radius to $\pi/4+\delta$. Two vectors oriented into this cap make an angle less than $\pi/2+2\delta$, which by the choice of $\delta$ is still acute. The selection probability has strictly increased, while the maximum selected size is still $c$. Hence $mp_k<c$, so $m\le\lceil c/p_k\rceil-1$.
\end{proof}

\paragraph{Spherical cap probabilities.}
For a uniform unit vector $V$ in $\mathbb R^n$, write $s_n(u)=\Pr(V_1>u)$. We will use one estimate for both the Ramsey and the Tur\'an bounds. For $n\ge2$ the density of $V_1$ is $c_n(1-x^2)^{(n-3)/2}$ on $(-1,1)$, where
\[
 c_n=\frac{\Gamma(n/2)}{\sqrt\pi\,\Gamma((n-1)/2)}
      \sim\sqrt{\frac{n}{2\pi}}.
\]
For $0<u<1$ put $A_n(u)=c_n(1-u^2)^{(n-1)/2}/((n-1)u)$. Integration by parts gives
\[
 0\le A_n(u)-s_n(u)
 =\frac{c_n}{n-1}\int_u^1 \frac{(1-x^2)^{(n-1)/2}}{x^2}\,dx
 \le\frac{s_n(u)}{(n-1)u^2}.
\]
Thus $s_n(u)\sim A_n(u)$ whenever $nu^2\to\infty$. We also have the uniform estimate
\[
 s_n(u)\asymp \frac{(1-u^2)^{(n-1)/2}}{1+\sqrt n\,u}\qquad(0\le u<1),
\]
with absolute comparison constants. For $u\ge1/\sqrt n$ this follows from the integration bounds. For $u\le1/\sqrt n$ both sides are bounded above and below by positive constants, using monotonicity and the bound at $1/\sqrt n$.

At $u=1/\sqrt2$ this gives $p_k=2s_k(u)\sim\sqrt{8/(\pi k)}\,2^{-k/2}$. Integrating the density directly in dimensions two through four gives
\[
 p_1=1,\qquad p_2=\tfrac12,\qquad p_3=1-1/\sqrt2,\qquad p_4=\tfrac12-1/\pi .
\]

\paragraph{Larger caps and Ramsey numbers.}
Orienting every selected vector toward a cap center also bounds the number of mutually negative inner products in a larger cap. The cap estimate below uses the squared norm of a sum of vectors, as in spherical-code bounds. See Barg and Musin~\cite{BargMusin} for the cap setting.

Set $B_1=1$. For $k\ge2$ and each integer $t\ge2$, let $p_{k,t}$ be the fraction of the unit sphere in $\mathbb R^k$ covered by two opposite caps of angular radius $\arccos(1/\sqrt t)$, so that
\[
 p_{k,t}=2s_k(1/\sqrt t)=
 \frac{\displaystyle\int_0^{\arccos(1/\sqrt t)}\sin^{k-2}\theta\,d\theta}
      {\displaystyle\int_0^{\pi/2}\sin^{k-2}\theta\,d\theta}.
\]
Thus $p_{k,2}=p_k$. With $R$ denoting the two-color Ramsey number, define
\begin{equation}\label{eq:capbound}
 B_k=\min\left\{
  2^{k-1}q_k,\
  \left\lceil\frac{q_k}{p_{k,2}}\right\rceil-1,\
  \min_{\substack{t\in\mathbb Z\\2\le t\le 2^{k-1}}}
    \left\lfloor\frac{R(t,q_k+1)-1}{p_{k,t}}\right\rfloor
 \right\}\qquad(k\ge2).
\end{equation}

\begin{proposition}\label{prop:cap-ramsey}
With $B_k$ as in~\eqref{eq:capbound}, every locally Pareto-maximal tuple with positive indices only has a realization on at most $B_k$ parts in either model. The same holds for negative indices only in the signed model. The block values are the two endpoints of the respective model. Allowing every integer $t\ge2$ in~\eqref{eq:capbound} gives the same $B_k$. Its asymptotic growth satisfies
\begin{equation}\label{eq:capgrowth}
 \sqrt{3/2}\le\liminf_{k\to\infty}\frac{\log B_k}{\sqrt{k\log k}}
 \le\limsup_{k\to\infty}\frac{\log B_k}{\sqrt{k\log k}}\le\sqrt3 .
\end{equation}
\end{proposition}
\begin{proof}
By prefix completion it suffices to treat the first $k$ positive indices. Negating a signed kernel also gives the assertion for its first $k$ negative indices. The case $k=1$ follows from Proposition~\ref{prop:pure}, so assume $k\ge2$ and put $q=q_k$.

\emph{Counting the types in a cap.}
Take a minimum-order realization with $m$ parts and normalize its feature vectors $z_1,\ldots,z_m$ to unit length in $\mathbb R^k$. Fix an integer $t\ge2$ and a unit vector $u$. Select the indices for which $|u\cdot z_i|>1/\sqrt t$, and for each selected index choose the sign of $v_i=\pm z_i$ so that $u\cdot v_i>1/\sqrt t$. On these indices join $i$ to $j$ when $v_i\cdot v_j>0$. By strict separation no inner product between distinct oriented vectors is zero. The proof of Proposition~\ref{prop:pure} bounds every clique by $q$, since its original vectors admit orientations making all pairwise inner products positive.

For an independent set of size $t$, the sum $v$ of its oriented vectors would satisfy
\[
 t<(u\cdot v)^2\le\|v\|^2=t+2\sum_{i<j}v_i\cdot v_j<t.
\]
Here the first inequality comes from the cap threshold, and the last from the negative inner products. Thus at most $R(t,q+1)-1$ indices are selected. Averaging over uniform $u$ gives $mp_{k,t}\le R(t,q+1)-1$, hence the rounded bound in~\eqref{eq:capbound}.
Proposition~\ref{prop:pure} supplies the orthant and fixed-cap bounds in~\eqref{eq:capbound}. To see why its minimum uses only finitely many $t$, consider the disjoint union of $t-1$ cliques of size $q$. Its independence number is $t-1$, so $R(t,q+1)-1\ge(t-1)q$. For $t>2^{k-1}$ we have $(t-1)q\ge 2^{k-1}q$. Since $p_{k,t}\le1$, the rounded Ramsey term in this range is at least the orthant bound.

\emph{Choosing the cap radius.}
Put $T=\sqrt{k/\log k}$. Uniformly for $t/T$ in a compact subinterval of $(0,\infty)$, the cap estimate at $u=1/\sqrt t$ gives
\[
 -\log p_{k,t}=-\tfrac{k-1}{2}\log(1-1/t)+O(\log k)
               =\frac{k}{2t}+O(k/t^2+\log k).
\]
Choose integers $t\sim bT$ for a fixed $b>0$. Since $q=\binom{k+1}{2}$, the Erd\H{o}s--Szekeres bound~\cite{ES} gives
\[
 \log R(t,q+1)
 \le\log\binom{t+q-1}{t-1}
 \le(t-1)\log\frac{e(t+q-1)}{t-1}
 =\bigl(\tfrac32+o(1)\bigr)t\log k.
\]
Using this choice in~\eqref{eq:capbound} and adding the logarithms of the two factors gives
\[
 \log B_k\le
 \left(\frac{1}{2b}+\frac{3b}{2}+o(1)\right)\sqrt{k\log k}.
\]
The coefficient is smallest at $b=1/\sqrt3$, proving the upper estimate in~\eqref{eq:capgrowth}.

\emph{A lower estimate for the explicit expression $B_k$.}
We show that
\[
 \liminf_{k\to\infty}\frac{\log B_k}{\sqrt{k\log k}}\ge\sqrt{3/2}.
\]
The orthant and fixed-cap terms have logarithms of order $k$, the latter by the estimate for $p_{k,2}=p_k$ above. For the remaining terms set $\delta=k^{-3/2}\log k$. Uniformly for $T/3\le t\le2T$, take
\[
 N=\left\lfloor\exp\!\left(\frac{t-1}{2}\log(1/\delta)-1\right)\right\rfloor .
\]
In a random graph on $N$ vertices with independent edge probability $1-\delta$, the expected numbers of independent $t$-sets and $(q+1)$-cliques are bounded respectively by
\[
 N^t\delta^{\binom t2}\le e^{-t},\qquad
 \exp\bigl((q+1)(\log N-\delta q/2)\bigr)=o(1).
\]
Indeed $\log N=O(\sqrt{k\log k})$, whereas $\delta q/2\sim\sqrt{k}\log k/4$. Hence $R(t,q+1)-1\ge N$ and its logarithm is at least $(3/4-o(1))t\log k$. The cap estimate above gives $-\log p_{k,t}\ge(1/2-o(1))k/t$ uniformly in the same range. Adding these bounds and using the arithmetic--geometric mean inequality gives at least $(\sqrt{3/2}-o(1))\sqrt{k\log k}$ for the logarithm of the unrounded term. For $t<T/3$ use monotonicity of $p_{k,t}$ and the cap estimate at $t=\lceil T/3\rceil$. For $t>2T$ use Ramsey monotonicity and the graph construction at $t=\lfloor2T\rfloor$. Both outer ranges give at least $(3/2-o(1))\sqrt{k\log k}$. Integer rounding changes these logarithms by $o(1)$, which proves the lower estimate in~\eqref{eq:capgrowth}.
\end{proof}

\paragraph{Counting nonacute pairs in a cap.}
A one-sided cap gives more information about two vectors at an obtuse angle. Conditional on selecting one of them, the other has a smaller chance of selection. We use this observation to estimate how many edges are missing from the graph of acute pairs inside the cap.

\begin{proposition}[A spherical cap and Tur\'an's bound]\label{prop:acute-cap-turan}
Let $v_1,\ldots,v_m$ be unit vectors in $\mathbb R^k$, with $k\ge3$. Suppose every subfamily with pairwise strictly positive inner products has at most $q$ members. For $0<a<1/\sqrt2$, put
\[
 p=s_k(a),\qquad b=\frac{a}{\sqrt{1-a^2}},\qquad p'=s_{k-1}(b).
\]
Whenever $q p'<p$, we have
\begin{equation}\label{eq:turan-acute-count}
 m\le\left\lfloor\frac{q(1-p')}{p-q p'}\right\rfloor .
\end{equation}
In particular, if $q=O(k^2)$, then
$\log m\le(1+o(1))\sqrt{k\log k}$ as $k\to\infty$.
\end{proposition}

\begin{proof}
Choose a uniform unit vector $U$ and let $X$ count the indices $i$ for which $U\cdot v_i>a$. Then $\mathbb E X=mp$. On the selected indices join pairs with strictly positive inner product. Tur\'an's theorem~\cite{Turan} bounds the number of edges by $(1-1/q)X^2/2$. Thus the number $Y$ of nonedges satisfies $Y\ge (X^2/q-X)/2$.

For a pair with $v_i\cdot v_j=r\le0$, simultaneous selection is impossible when $r=-1$. Otherwise write $v_j=r v_i+\sqrt{1-r^2}\,e$ with $e$ a unit vector orthogonal to $v_i$. If both vectors are selected, then $U\cdot e>a$. Conditional on $U\cdot v_i=x$ with $a<x<1$, the scalar $U\cdot e$ has the distribution of $\sqrt{1-x^2}\,V_1$ for a uniform unit vector $V$ in $\mathbb R^{k-1}$. The conditional probability of selecting $j$ is therefore at most $s_{k-1}(a/\sqrt{1-x^2})\le s_{k-1}(a/\sqrt{1-a^2})=p'$. Summing over all pairs and using $\mathbb E X^2\ge (mp)^2$ gives
\[
 \frac{(mp)^2/q-mp}{2}\le\mathbb E Y\le\binom m2 pp',
\]
which gives~\eqref{eq:turan-acute-count} after rounding down.

To choose the radius, apply the uniform cap estimate to $p=s_k(a)$ and $p'=s_{k-1}(b)$. For $0<a\le1/3$ the factors $1+\sqrt k\,a$ and $1+\sqrt{k-1}\,b$ have bounded ratio. Since $1-b^2=(1-2a^2)/(1-a^2)$, taking logarithms gives
\[
 \log\frac{p'}p
 =\frac{k}{2}\bigl(\log(1-2a^2)-2\log(1-a^2)\bigr)+O(1)
 =-\frac{ka^4}{2}+O(1+ka^6).
\]
Choose $ka^4/2=2\log k+2\log\log k$. Then $ka^6=o(1)$ and $q p'/p=o(1)$ for $q=O(k^2)$. The same cap estimate gives $-\log p=ka^2/2+O(ka^4+\log k)=(1+o(1))\sqrt{k\log k}$. Substituting in~\eqref{eq:turan-acute-count} proves the asymptotic bound.
\end{proof}

Set $U_k=B_k$ for $k=1,2$. For $k\ge3$ and $0<a<1/\sqrt2$, write $p=s_k(a)$ and $p'=s_{k-1}(a/\sqrt{1-a^2})$, and define
\begin{equation}\label{eq:pure-combined}
 U_k=\min\left\{B_k,\;
 \inf_{\substack{0<a<1/\sqrt2\\ q_k p'<p}}
   \left\lfloor\frac{q_k(1-p')}{p-q_kp'}\right\rfloor\right\}.
\end{equation}
Admissible $a$ exist since $p$ has a positive limit and $p'\to0$ as $a\uparrow1/\sqrt2$.

For a positive tuple in either model, Proposition~\ref{prop:pure} bounds every acute subfamily of the unit feature directions by $q_k$. Thus Proposition~\ref{prop:acute-cap-turan} with $q=q_k$ gives the second term in~\eqref{eq:pure-combined}, and Proposition~\ref{prop:cap-ramsey} gives the first. Negation gives the same bound for a negative tuple in the signed model. For ordinary negative tuples we may apply~\eqref{eq:turan-acute-count} directly with $q=q_k+k$, or use Proposition~\ref{prop:transfer} to transfer a signed realization at a cost of at most $k$ additional parts. Consequently,
\begin{equation}\label{eq:intropure}
 \begin{aligned}
 M_{K,\varnothing}&\le U_k, &
 M^\pm_{K,\varnothing}=M^\pm_{\varnothing,K}&\le U_k,\\
 M_{\varnothing,K}&\le M^\pm_{K,\varnothing}+k\le U_k+k.
 \end{aligned}
\end{equation}
For example, when $k=3$ the cap of angular radius $\pi/4$ gives $20$ parts for ordinary positive tuples and either sign in the signed model. Transfer gives $23$ parts for ordinary negative tuples.

\paragraph{Growth of the explicit pure-sign bound.}
We claim that
\begin{equation}\label{eq:pure-growth}
  \lim_{k\to\infty}\frac{\log U_k}{\sqrt{k\log k}}=1.
\end{equation}
The choice of $a$ in Proposition~\ref{prop:acute-cap-turan} gives the upper bound. For the lower bound write $a_*=(4\log k/k)^{1/4}$ and fix $0<\varepsilon<1$. We claim that every admissible $a$ exceeds $(1-\varepsilon)a_*$ for sufficiently large $k$. Indeed, for $a\le(1-\varepsilon)a_*$ the ratio estimate in that proof gives
\[
 \log(q_k p'/p)=2\log k-ka^4/2+O(1)
 \ge 2\bigl(1-(1-\varepsilon)^4\bigr)\log k+O(1)>0,
\]
since $k a_*^6=o(1)$. This contradicts admissibility.

For an admissible threshold $a$, $p'\le1/2$ and $p=s_k(a)\le s_k((1-\varepsilon)a_*)$. Hence
\[
 \frac{q_k(1-p')}{p-q_kp'}\ge\frac{q_k}{2s_k((1-\varepsilon)a_*)}.
\]
The logarithm of the right side is $((1-\varepsilon)^2+o(1))\sqrt{k\log k}$ by the cap estimate. The bound is uniform in $a$, and rounding down changes the logarithm by $o(1)$. Letting $\varepsilon\downarrow0$ gives the desired lower bound for the second term in~\eqref{eq:pure-combined}. The first term has the stronger lower estimate~\eqref{eq:capgrowth}. This proves~\eqref{eq:pure-growth}.

Since $\log k=o(\sqrt{k\log k})$, equation~\eqref{eq:pure-growth} also gives $\log(U_k+k)\sim\sqrt{k\log k}$. The bounds $U_k$ and $U_k+k$ in~\eqref{eq:intropure} depend only on $k=\max K$, which proves the uniform assertion of Theorem~\ref{thm:purebounds}.

The cap exclusion uses positive definiteness. To see the obstruction for a mixed signature, take the form
$[z,z']=x\cdot x'-yy'$ on $\mathbb R^2\times\mathbb R$. Fix a cap radius $0<\varepsilon<\pi/2$ and any integer $m\ge2$. Choose distinct $\theta_1,\ldots,\theta_m$ in $(-\varepsilon,\varepsilon)$, then choose $c\in(0,1)$ with $c^2>\max_{i\ne j}\cos(\theta_i-\theta_j)$. The vectors $z_i=(\cos\theta_i,\sin\theta_i,c)$ satisfy $[z_i,z_i]=1-c^2>0$ and $[z_i,z_j]<0$ for $i\ne j$. Each normalized vector lies in the cap of radius $\varepsilon$ about $(1,0,c)/\sqrt{1+c^2}$, since its inner product with the center is $(\cos\theta_i+c^2)/(1+c^2)\ge\cos\theta_i>\cos\varepsilon$. This example explains why the mixed-sign proof uses the bounds on homogeneous sets from Proposition~\ref{prop:cliques} together with a hyperplane partition.

\subsection{Transfer from signed to ordinary graphons}\label{sec:transfer}

For sums over initial segments, the Chalmers--Lewicki variational formula~\cite{CL} and the matrix bound and doubled construction of Sivashankar, Tang and Wakhare~\cite[Theorem~2.3 and proof of Proposition~5.1]{STW} yield the projection-constant identity below. The same construction transfers all the selected spectral coordinates simultaneously.

Let $S$ be a signed graphon. Its \emph{balanced lift} is the ordinary graphon on $[0,1]\times\{-1,1\}$ with the uniform measure on the sign coordinate, given by
\[
 V_S((u,\sigma),(v,\tau))=\frac{1+\sigma\tau S(u,v)}{2}.
\]
On odd functions $\sigma f(u)$ the operator $2T_{V_S}$ acts as $T_S$, and on even functions it is the projection onto the constants. Since $\|T_S\|\le1$, the additional eigenvalue $1$ occupies the first positive position, including when it is tied. Thus for every $i\ge1$,
\[
  \mu_{i+1}(V_S)=\tfrac12\mu_i(S),\qquad
  \nu_i(V_S)=\tfrac12\nu_i(S).
\]
Thus a signed tuple $z$ gives the ordinary tuple $z/2$ after shifting the positive indices up by one. For example, $S\equiv1$ lifts to two disjoint cliques of equal mass, with $\mu_2(V_S)=1/2$.

\begin{corollary}[Transfer of maximizing eigenvalue tuples]\label{cor:transfer-sums}
Let $I,J$ be finite index sets with $I\cup J\ne\varnothing$, and put $I+1=\{i+1:i\in I\}$. Write $F=F_{I+1,J}$ for the ordinary feasible set and $F^\pm=F^\pm_{I,J}$ for the signed feasible set. If $h:F\to\RR$ admits a positive first-order expansion relative to $F$, then
\[
 \max_{x\in F}h(x)=\max_{z\in F^\pm}h(z/2),\qquad
 \argmax_{x\in F}h(x)
 =\left\{\frac z2:z\in\argmax_{u\in F^\pm}h(u/2)\right\}.
\]
In particular, the hypothesis holds if $h$ extends to a differentiable function on an open neighborhood of $F$ whose partial derivatives are strictly positive on $F$.
\end{corollary}

\begin{proof}
The balanced lift gives $\tfrac12 F^\pm\subseteq F$. The first-order expansion makes $h$ continuous, so it attains its maximum on the compact set $F$. By Lemma~\ref{lem:local}, every maximizing tuple $x$ is locally Pareto-maximal. Proposition~\ref{prop:transfer} below then gives $2x\in F^\pm$, since $1\notin I+1$. Thus $\tfrac12 F^\pm$ contains every maximizing tuple in $F$, which proves both identities.
\end{proof}

The maximum-value identity also holds for continuous $h$ nondecreasing on coordinatewise comparable pairs in $F$. Indeed, for any ordinary $W$ put $S=2W-1$. Since $2T_W=T_S+\mathbf1\otimes\mathbf1$, rank-one interlacing gives $2\mu_{i+1}(W)\le\mu_i(S)$, and $-2T_W\preceq -T_S$ gives $2\nu_j(W)\le\nu_j(S)$. Thus the ordinary tuple of $V_S$ dominates that of $W$. Under either hypothesis, if $h$ extends to a positively homogeneous function $\widetilde h$ of degree $\alpha>0$ on the nonnegative orthant, then $h(z/2)=2^{-\alpha}\widetilde h(z)$ for $z\in F^\pm$. Hence the common maximum is $2^{-\alpha}\max_{z\in F^\pm}\widetilde h(z)$.

For a nonempty finite set $J$, suppose the same function $h$ admits a positive first-order expansion relative to each of the ordinary feasible sets $F_{J+1,\varnothing}$ and $F_{\varnothing,J}$. Applying the corollary to each set and using $\nu_j(S)=\mu_j(-S)$ gives
\[
\begin{aligned}
 \max_W h\bigl((\mu_{j+1}(W))_{j\in J}\bigr)
 &=\max_W h\bigl((\nu_j(W))_{j\in J}\bigr)\\
 &=\max_S h\bigl((\mu_j(S)/2)_{j\in J}\bigr),
\end{aligned}
\]
where $W$ ranges over ordinary graphons and $S$ over signed graphons. For $h(x)=\sum_{j\in J}a_jx_j$ with $a_j\ge0$, the common value is $\tfrac12\max_S\sum_{j\in J}a_j\mu_j(S)$. In particular, taking $J=[k]$ and all weights equal to one gives
\[
 \max_W\sum_{i=2}^{k+1}\mu_i(W)
 =\max_W\sum_{j=1}^k\nu_j(W)=\frac{c_k}{2}.
\]
Section~\ref{sec:projection} identifies the signed maximum with the maximal real projection constant $c_k$. For $k=2$, $c_2=4/3$ gives $2/3$ for both ordinary maxima.

\begin{proposition}[Transfer when the first positive index is omitted]\label{prop:transfer}
Suppose $I\cup J\ne\varnothing$ and $1\notin I$. Put $K=\{i-1:i\in I\}$, $a=\max(K\cup\{0\})$ and $b=\max(J\cup\{0\})$. If $x\in F_{I,J}$ is locally Pareto-maximal, then $2x\in F^\pm_{K,J}$ is locally Pareto-maximal. A $\{-1,1\}$-valued realization of $2x$ on $m$ parts gives a $\{0,1\}$-valued realization of $x$ on at most $\min\{2m,m+a+b\}$ parts. In particular,
\begin{equation}\label{eq:transfer-shift}
 M_{I,J}\le \min\{2M^\pm_{K,J},\,M^\pm_{K,J}+a+b\}.
\end{equation}
When $I=\varnothing$ and $k=\max J$, negation in the signed model and the pure-sign estimate give $M_{\varnothing,J}\le M^\pm_{J,\varnothing}+k\le U_k+k$.
\end{proposition}

\begin{proof}
\emph{Shifting the positive indices.}
Given a signed graphon $S$, enlarge the base space by an independent sign $\sigma$ of mean $c\in[0,1]$. The ordinary graphon
\[
 V_c((u,\sigma),(v,\tau))=\tfrac12(1+\sigma\tau S(u,v))
\]
has a simple operator representation. On the image of the isometry $f\mapsto\sigma f$, the switched kernel acts as $T_S$ and it vanishes on the orthogonal complement. The projection of the constant function onto this copy corresponds to $c\mathbf1$ and its orthogonal component has norm $s_c=\sqrt{1-c^2}$. Thus, up to zero eigenvalues, $2T_{V_c}$ is equivalent to
\[
 A_c=(T_S\oplus0)+v_c\otimes v_c,\qquad v_c=(c\mathbf1,s_c)
\]
on $L^2[0,1]\oplus\mathbb R$. At $c=0$ this is the balanced lift defined at the start of this subsection, so $2\pi_{I,J}(V_0)=\pi_{K,J}(S)$ for every $S$.

Now choose $W$ realizing $x$, set $S=2W-1$, and write $A=2T_W=T_S+\mathbf1\otimes\mathbf1$. We show that $\pi_{I,J}(V_c)\ge x$ throughout the path. For a selected positive threshold $t=2\mu_i(W)>0$, interlacing gives $t\le\mu_{i-1}(S)\le1$ because $i\ge2$. Let $E$ be spanned by orthonormal eigenfunctions for the $i$ largest eigenvalues of $A$. Then $A-tI$ is positive semidefinite on $E$. For $c>0$, lift $E$ by the injective map $\Phi_c u=(u,s_c\langle\mathbf1,u\rangle/c)$. The identity
\[
 \langle(A_c-tI)\Phi_c u,\Phi_c u\rangle
 =\langle(A-tI)u,u\rangle+
       (1-t)\frac{s_c^2}{c^2}|\langle\mathbf1,u\rangle|^2
\]
preserves the threshold inequality. For negative thresholds use $u\mapsto(u,0)$, since $\langle A_c(u,0),(u,0)\rangle\le\langle Au,u\rangle$. Min--max proves the claimed domination for $c>0$ and norm continuity gives it at $c=0$. At $c=1$ the tuple equals $x$. Local Pareto maximality isolates $x$ in its set of dominators, so this entire continuous path has tuple $x$. In particular $\pi_{K,J}(S)=2x$. The balanced lift sends every signed feasible tuple $y$ to the ordinary feasible tuple $y/2$. Local Pareto maximality of $x$ now implies the same property for $2x$.

\emph{Counting the parts.}
Let $S$ now be any $m$-part signed endpoint realization of $2x$. Its balanced lift uses $2m$ parts. For the second bound, choose orthonormal eigenfunctions of $T_S$ for its first $a$ positive and first $b$ most negative eigenvalues, omitting zero entries. Allow the sign on part $i$ of mass $p_i$ to have mean $c_i$. For each retained eigenfunction $f$, impose $\sum_i p_i c_i f(i)=0$. The resulting section of $[-1,1]^m$ contains the origin. At any vertex at most $a+b$ coordinates are interior, since any larger set of coordinates supports a nonzero perturbation preserving all the equations. Split each part according to the masses $p_i(1\pm c_i)/2$, discarding zero masses. This gives at most $m+a+b$ parts.

On the split parts define $S'((u,\sigma),(v,\tau))=\sigma\tau S(u,v)$. This switched kernel has the nonzero spectrum of $S$, and its retained eigenfunctions $\sigma f$ have mean zero. Adding the constant kernel therefore preserves their eigenvalues. For each retained negative index $j$, the first $j$ switched negative eigenfunctions thus give the lower bound $\nu_j(S')$ for the new magnitude. Positive semidefinite order gives the reverse bound. For a retained positive magnitude $\mu_j(S')>0$, the first $j$ switched positive eigenfunctions belong to the spectral subspace of this operator for $[\mu_j(S'),\infty)$. A nonnegative top eigenfunction also lies in that subspace and has positive mean, so its dimension is at least $j+1$. Interlacing gives the reverse bound at index $j+1$ and also handles zero targets. Thus $(1+S')/2$ realizes $x$ with ordinary endpoint values. Taking $m\le M^\pm_{K,J}$ proves~\eqref{eq:transfer-shift}.
\end{proof}

\paragraph{Dimension lower bounds.}
Let $K$ be a nonempty finite set of indices and put $k=\max K$. Then $M_{K,\varnothing}\ge k$ and $M_{\varnothing,K}\ge k+1$.
In the signed model $M^\pm_{K,\varnothing}=M^\pm_{\varnothing,K}\ge k+1$ for $k\ge2$.
The $k$th magnitude is positive for $k$ equal disjoint cliques in the ordinary positive case, for a balanced complete $(k+1)$-partite graphon in the ordinary negative case, and for the sign matrix $2I_{k+1}-\mathbf1\mathbf1^{\mathsf T}$ on equal parts in the signed positive case. Negation gives the signed negative case. Since all magnitudes lie in $[0,1]$, maximizing the $k$th magnitude plus a sufficiently small positive multiple of the sum of the other selected coordinates forces the $k$th magnitude to stay positive. Rank gives at least $k$ parts, and every nonzero ordinary graphon has a positive eigenvalue as well. In the signed model, $k$ parts with $k$ positive eigenvalues would give a positive definite sign matrix. Its diagonal would consist of ones, but every $2\times2$ principal minor would vanish.

\subsection{Sharp part counts for one or two extreme eigenvalues}

\begin{theorem}\label{thm:small-prefix}
For the five full prefixes $([r],[s])$ with $1\le r+s\le2$, the values of $M_{[r],[s]}$ and $M^\pm_{[r],[s]}$ are
\[
\begin{array}{lccccc}
\toprule
(r,s)&(1,0)&(0,1)&(1,1)&(2,0)&(0,2)\\
\midrule
\text{Ordinary graphons}&1&2&3&3&4\\
\text{Signed graphons}&1&1&2&3&3\\
\bottomrule
\end{array}
\]
Each lower bound already holds for a strictly positive linear objective on the indicated coordinates.
\end{theorem}

\begin{proof}
For a single coordinate the feasible set is an interval by scaling. The constant kernels $1$ and $-1$ give the signed extrema, and $1$ gives the ordinary positive extremum. For ordinary $W$, the constant kernel is positive semidefinite, so $-2T_W\preceq T_{1-2W}$ and $2\nu_1(W)\le\|T_{1-2W}\|\le1$. The balanced complete bipartite graphon attains equality. A one-part ordinary graphon has no negative eigenvalue.

For the positive pair, Paulin realizes the outer elliptic arcs in both models by three-part graphons with endpoint block values~\cite[Corollary~2.1, Theorem~2.2 and Remark~2.2]{Paulin}. Scaling fills every radius, so every locally Pareto-maximal point lies on the corresponding arc. The maximum of $\mu_1+\mu_2$ is $8/7$ in the ordinary model and $4/3$ in the signed model. On two parts this sum is at most one. Indeed, with two positive eigenvalues it equals the quotient trace, bounded by one, and with fewer it is at most the Hilbert--Schmidt norm, also bounded by one. Negation gives the signed negative pair.

For the ordinary mixed pair, Hou and Lu give three-part boundary constructions and show that $3\mu_1+5\nu_1$ requires three parts~\cite[Theorem~1.2 and Corollary~G.4]{HouLu}. For the signed pair, $\mu_1^2+\nu_1^2\le1$ by the Hilbert--Schmidt bound. On parts of masses $p,1-p$, the sign matrix $\bigl(\begin{smallmatrix}1&1\\1&-1\end{smallmatrix}\bigr)$ has weighted quotient of squared Frobenius norm one and determinant $-2p(1-p)$. Its eigenvalue pair traces the quarter-circle continuously between $(0,1)$ and $(1,0)$, and scaling fills the quarter disk. Its unique maximizer of $\mu_1+\nu_1$ has both coordinates positive and requires two parts.

It remains to treat $(x,y)=(\nu_1,\nu_2)$ in the ordinary model. For $S=1-2W$, min--max gives $2\nu_i(W)\le\mu_i(S)$. Paulin's signed-matrix inequality~\cite[Theorem~2.2]{Paulin} gives $g(\mu_1(S),\mu_2(S))\le1$, where
\[
 g(u,v)=\frac{u^2+uv+v^2}{u+v},\qquad g(0,0)=0 .
\]
When $\mu_2(S)>0$, the matrix inequality extends to graphons by equal-part approximation and spectral continuity. When $\mu_2(S)=0$, it reduces to $\mu_1(S)\le1$, which follows from $\|T_S\|\le1$. On the nonnegative quadrant $g$ is homogeneous of degree one and strictly increasing in each coordinate, since $\partial_v g=v(2u+v)/(u+v)^2$ away from the origin and $g$ is symmetric. Thus $2g(x,y)\le1$, the middle-panel inequality below Figure~\ref{fig:ordinary-pairs}.

Take a point on the outer arc. Put $q=1-2y-x$. The arc equation gives $q(x+y)=x(x-y)$, so $q\ge0$. Take a triangle on parts $1,2,3$ and a fourth part joined only to part $3$, with respective masses $(y,y,x,q)$. All four diagonal block values are zero. For $x>y>0$, the difference of the first two part indicators has eigenvalue $-y$. On functions equal on these two parts, the quotient and its determinant at $-x$ satisfy
\[
 C=\begin{pmatrix}y&x&0\\2y&0&q\\0&x&0\end{pmatrix},
 \qquad
 \det(C+xI)=x\bigl[x(x-y)-q(x+y)\bigr]=0 .
\]
The matrix $C$ is similar to a symmetric quotient. Its other two eigenvalues are real, with sum $x+y$ and product $yq$, so both are nonnegative. At the endpoints the construction gives the balanced complete bipartite and tripartite graphons, whose ranks give their minimum orders. Scaling fills each radius of the middle region. Strict coordinatewise increase of $g$ shows that its outer arc is exactly the locally Pareto-maximal set.

Suppose a graphon on at most three parts realizes $x>y>0$ on the arc. Its quotient also has a positive eigenvalue, so its spectrum is $\lambda,-x,-y$. Write $\sigma=x+y$. Its nonnegative trace gives $\lambda\ge\sigma$, while the arc equation gives $\sigma^2+x^2+y^2=\sigma$ and $\sigma(2\sigma-1)=2xy>0$. Since $0\le W\le1$,
\[
 \lambda^2+x^2+y^2=\int W^2\le\int W
   =\langle T_W\mathbf1,\mathbf1\rangle\le\lambda.
\]
Subtracting the arc identity gives $(\lambda-\sigma)(\lambda+\sigma-1)\le0$. The second factor is positive, so $\lambda=\sigma$ and equality holds throughout. The zero trace forces all diagonal blocks to vanish, and $\int W^2=\int W$ forces every block value to be zero or one. The positive determinant $\lambda xy$ then forces all three cross blocks to equal one. Equality in the Rayleigh quotient makes the graphon regular. Its three degrees are $1-p_i$, so all masses equal $1/3$, contradicting $x>y$.

For a strictly positive linear objective witnessing the lower bound, the point $(3/7,3/14)$ has outward normal proportional to $(8,5)$ on the ellipse $2(x^2+xy+y^2)=x+y$. Strict convexity of the defining quadratic makes it the unique maximizing pair for $8\nu_1+5\nu_2$. The maximum is $9/2$ and the four masses in the construction are $(3,3,6,2)/14$.
\end{proof}

If only the second coordinate is selected, the sharp ordinary counts drop to two parts for $\mu_2$ and three for $\nu_2$. Indeed Paulin's ordinary positive region gives $\mu_2\le1/2$, with equality for two disjoint cliques of equal mass. The middle-panel inequality below Figure~\ref{fig:ordinary-pairs} gives $\nu_2\le1/3$, attained by the balanced complete tripartite graphon. The ranks required at these extrema give the matching lower bounds. In the signed model the maximum of either second magnitude is $2/3$, attained with three parts. Two parts would have to carry two eigenvalues of the same sign and magnitude at least $2/3$, which contradicts the quotient trace bound $|\tr Q|\le1$. Lemma~\ref{lem:local} gives the general upper bounds for subsets of a prefix.

\begin{table}[ht]
\centering
\begin{tabular}{@{}lrrrr@{}}
\toprule
Largest selected index $k$ &1&2&3&4\\
\midrule
Ordinary graphons, positive indices &1&3&20&55\\
Ordinary graphons, negative indices &2&4&23&59\\
Signed graphons, either sign &1&3&20&55\\
\bottomrule
\end{tabular}
\caption{Upper bounds for the pure-sign part counts, uniform over nonempty index sets with maximum $k$. The bounds for $k=3,4$ use the $\pi/4$ cap and the transfer of Proposition~\ref{prop:transfer}.}\label{tab:pure}
\end{table}

\begin{proposition}[The ordinary pair $(\mu_2,\nu_1)$]\label{prop:mixed-quarter-disk}
The feasible region of $(x,y)=(\mu_2,\nu_1)$ for ordinary graphons is
\[
 F_{\{2\},\{1\}}=\{(x,y):x,y\ge0,\ x^2+y^2\le 1/4\}.
\]
On the circular arc, every point with $x,y>0$ requires exactly four parts, even when arbitrary block values in $[0,1]$ are allowed. Each axis endpoint requires exactly two. All points on the arc admit $\{0,1\}$-valued realizations with these part counts. In particular, $M_{\{2\},\{1\}}=4$.
\end{proposition}

\begin{proof}
Write $r=\mu_1(W)$. The Hilbert--Schmidt identity, the pointwise inequality $W^2\le W$ and the Rayleigh quotient of $\mathbf1$ give
\[
 r^2+x^2+y^2\le\int_{[0,1]^2}W^2\le\int_{[0,1]^2}W\le r.
\]
Hence $x^2+y^2\le r(1-r)\le1/4$. Conversely, the two-part signed construction in the proof of Theorem~\ref{thm:small-prefix} realizes every point of the unit quarter-circle as $(\mu_1(S),\nu_1(S))$. Its balanced lift from Section~\ref{sec:transfer} is an ordinary $\{0,1\}$-valued step graphon on at most four parts with pair $(\mu_2,\nu_1)=\tfrac12(\mu_1(S),\nu_1(S))$. This realizes the whole circular arc, and scaling fills the quarter disk. At $x=y=1/(2\sqrt2)$ the equal-mass lift gives the path with a loop at each endpoint used by Brooks, Linz and Lu~\cite[Theorem~4 and Remark~2]{BLL}.

Suppose $x,y>0$ and $x^2+y^2=1/4$. Equality throughout the preceding inequalities forces $r=1/2$, $W\in\{0,1\}$ almost everywhere and $T_W\mathbf1=\tfrac12\mathbf1$. Thus in any step realization the ones in each row select parts of total mass $1/2$. With at most three positive part masses, each such subset or its complement is a singleton of mass $1/2$. There is at most one complementary pair of such subsets, so the block matrix has at most two distinct rows and rank at most two. Yet $x>0$ gives two positive eigenvalues counting multiplicity, and $y>0$ gives a negative eigenvalue. This proves the four-part lower bound.

Two disjoint cliques of equal mass realize $(1/2,0)$, and the balanced complete bipartite graphon realizes $(0,1/2)$. A one-part ordinary graphon has $\mu_2=\nu_1=0$. Finally, the circular arc is exactly the set of locally Pareto-maximal points of the quarter disk, which gives the stated value of $M_{\{2\},\{1\}}$.
\end{proof}

\subsection{Application to projection constants}\label{sec:projection}
We use the identity $c_k=\sup_{n\ge k}\lambda(k,n)$ and the monotonicity of $\lambda(k,n)$ in $n$, recalled in~\cite[Section~1.1]{KMMP}.

\begin{proof}[Proof of Corollary~\ref{cor:projection}]
The Chalmers--Lewicki formula~\cite{CL}, in the form of~\cite[Theorem~1]{FS} and~\cite[Theorem~2.1]{KMMP}, expresses $\lambda(k,n)$ as the maximum sum of the $k$ largest eigenvalues of $Q(B,p)$ over symmetric sign matrices of order $n$ with diagonal one and masses in the closed simplex. Thus $\lambda(k,n)\le H_k$, where $H_k$ is the signed graphon maximum of $\sum_{i=1}^k\mu_i$. Choose a minimum-order realization of a maximizing tuple. Write $m$ for its order and $a$ for the number of positive tested eigenvalues. The constant graphon shows $H_k\ge1$, so $a\ge1$. By~\eqref{eq:sign} the $m$ feature directions have no orthogonal pair and every diagonal block equals one.

Adding $k-a$ zero eigenvalues suffices to pad the positive spectrum in the matrix formula. To bound the resulting order, embed the unit feature directions in $\mathbb R^k$ and append $k-a$ copies of any one of them. Among the original directions, at most $q_a=\binom{a+1}{2}$ can be oriented to have pairwise positive inner products: the mass and Gram equations in the proof of Proposition~\ref{prop:pure} have rank at most $q_a$ for $a$ tests. Thus in the enlarged family every such subfamily has at most $q_a+k-a\le q_k$ members, and no pair is orthogonal. These are exactly the hypotheses used in the orthant and cap counts of Propositions~\ref{prop:pure} and~\ref{prop:cap-ramsey}, which give $m+k-a\le B_k$. For $k\ge3$, Proposition~\ref{prop:acute-cap-turan} also applies, giving $m+k-a\le U_k$ by~\eqref{eq:pure-combined}. For $k=1,2$ this follows from $U_k=B_k$.

Now append $k-a$ zero-mass parts to the quotient. They supply the required zero eigenvalues, so the sum of its $k$ largest eigenvalues is $H_k$. Further zero-mass parts give any order $n\ge U_k$, with diagonal one and arbitrary symmetric signs on the new cross blocks. Hence $\lambda(k,n)=H_k$ for every $n\ge U_k$, and taking the supremum over $n$ gives $H_k=c_k$.
\end{proof}

\subsection{Why the extremality assumption matters}
In either model, the feasible set for $(I,J)=(\{1,2\},\{1\})$ has no uniform part bound. For $m\ge3$ take the Gram matrix $G$ of the planar unit vectors at angles $0,\theta,\ldots,(m-1)\theta$, where $\theta=\pi/[2(m-1)]$, and put $c=\cos\theta$. On $m$ equal parts use
\[
              B=\frac{G-(1-c)I_m}{c}.
\]
Its diagonal entries are one and off-diagonal entries lie in $[0,1]$. The two nonzero eigenvalues of $G$ are at least one, since the two endpoint vectors contribute the identity to the frame operator. Thus $B/m$ has two positive eigenvalues $x_1,x_2$ and $m-2$ copies of $-y=-(1-c)/(mc)$. Its trace gives $x_1+x_2=1+(m-2)y$. In either model the quotient of a $k$-part representative of $(x_1,x_2,y)$ has trace at most one and every eigenvalue is at least $-y$. Hence $x_1+x_2\le1+(k-2)y$ and $k\ge m$. Thus $m$ parts are necessary even when the block values of a representative may range over the whole interval of the model.

\section{Semialgebraic optimization}\label{sec:algebra}
A set is semialgebraic over a subfield $K\subseteq\RR$ if it is given by a finite Boolean combination of polynomial equalities and inequalities over $K$. A function is semialgebraic over $K$ if its graph is.

Fix one model and a uniform part bound $M$ from Theorem~\ref{thm:main}. Let $S_M$ be the set of tuples realized by endpoint-valued step graphons on at most $M$ parts. We can use matrices of order exactly $M$ by allowing zero masses. For each symmetric endpoint matrix $B$, write the masses as $p_i=t_i^2$ with $t_i\ge0$ and $\sum_i t_i^2=1$. The quotient is $Q=\diag(t)B\diag(t)$. Append $r+s$ zero eigenvalues to account for missing eigenvalues of either sign. The resulting ordered list is specified by
\[
 \xi_1\ge\cdots\ge\xi_{M+r+s},\qquad
 \prod_{i=1}^{M+r+s}(z-\xi_i)=z^{r+s}\det(zI_M-Q),
\]
where the identity in $z$ means equality of coefficients. Projecting onto the selected upper coordinates and the negatives of the selected lower coordinates, then taking the finite union over $B$, gives $S_M$. Thus $S_M$ is semialgebraic over $\mathbb Q$ by the Tarski--Seidenberg theorem~\cite{BCR}. It is compact by continuity of the ordered eigenvalues on the compact mass simplex.

\begin{proof}[Proof of Corollary~\ref{cor:introalg}]
The relative first-order expansion makes $h$ continuous on the compact set $F$, so $h$ attains a maximum. Since $S_M\subseteq F$ contains every maximizing tuple by Theorem~\ref{thm:main}, the maximum and the argmax of $h$ are the same on $F$ and $S_M$. It suffices that the graph $\Gamma$ of $h|_{S_M}$ be semialgebraic over $K$. The pairs $(x,v)\in\Gamma$ satisfying
\[
       w\le v\quad\text{for every }(y,w)\in\Gamma
\]
form a semialgebraic set over $K$ by quantifier elimination. Its two coordinate projections are $\argmax_F h$ and $\{\max_F h\}$. The unique element of a semialgebraic singleton in $\RR$ over $K$ is algebraic over $K$.

For real algebraic input, we may take a computable $M$ using the elementary binomial bound on Ramsey numbers. Quantifier elimination gives a defining formula for the argmax and an isolating description of the maximum. Sampling the nonempty set of maximizing matrix and mass parameters gives an endpoint matrix and real algebraic masses~\cite[Chapters 13--14]{BPR}.
\end{proof}

The coefficient field matters. For $I=\{1\}$ and $J=\varnothing$, the maximum of $h(x)=x+\tau$ is $1+\tau$ in both models. When $\tau$ is transcendental, this value is algebraic over $\mathbb Q(\tau)$ and transcendental over $\mathbb Q$.

\section{Consequences for finite graphs}\label{sec:finite-graphs}

Let $\mathcal G_n$ be the simple graphs on $n$ vertices in the ordinary model and the complete graphs with edge signs in $\{-1,1\}$ in the signed model. In either case the adjacency matrix $A_G$ has zero diagonal. For $n\ge\max(I\cup J)$ write
\[
 \Lambda_{I,J}(G)=\bigl((\lambda_i(A_G))_{i\in I},
                    (-\lambda_{n-j+1}(A_G))_{j\in J}\bigr),
 \qquad z(G)=\frac{\Lambda_{I,J}(G)}{n}.
\]
The graphon of $G$ acts as $A_G/n$ on functions constant on the $n$ equal vertex parts and vanishes on their orthogonal complement. Its selected tuple is therefore $x(G)=z(G)_+$, the coordinatewise positive part. In particular $x(G)\in F$.

The two tuples differ little even when a selected matrix eigenvalue has the opposite sign. An $i$-vertex principal submatrix of $A_G$ has operator norm at most $i-1$. Interlacing gives $\lambda_i(A_G)\ge -(i-1)$, and the same argument for $-A_G$ gives $\lambda_{n-j+1}(A_G)\le j-1$. Hence
\begin{equation}\label{eq:raw-clipped}
 \|z(G)-x(G)\|_\infty\le \frac{\max(I\cup J)-1}{n}.
\end{equation}
The conclusions also hold when signed graphs may have missing edges of weight zero. The upper bounds use only feasibility of $x(G)$ and~\eqref{eq:raw-clipped}, and the constructions use complete signed graphs.

\subsection{Blow-ups and error bounds}

\begin{theorem}\label{thm:finite-blowup}
Let $h$ satisfy the hypotheses of Theorem~\ref{thm:main} in the chosen model and put $H=\max_F h$. For some constant $C$ and all sufficiently large $n$,
\[
       0\le H-\max_{G\in\mathcal G_n}h(x(G))\le C/n.
\]
For each $x^*\in\argmax_F h$, one fixed endpoint matrix of order at most the part bound for $(I,J)$ has loopless blow-ups $G_n$ with $\|x(G_n)-x^*\|_\infty=O(n^{-1})$. The constant in this estimate may depend on the chosen realization.
\end{theorem}

\begin{proof}
Choose an endpoint matrix $B$ and positive masses $p_1,\ldots,p_m$ realizing $x^*$ as in Theorem~\ref{thm:main}. Round the numbers $np_i$ to nonnegative integers $n_i$ summing to $n$ with $|n_i-np_i|\le1$, and put $q_i=n_i/n$. Write $T(q)=\diag(\sqrt{q_1},\ldots,\sqrt{q_m})$. Since $p_i>0$,
\[
 |\sqrt{q_i}-\sqrt{p_i}|\le\frac{1}{n\sqrt{p_i}},
 \qquad \|T(q)BT(q)-T(p)BT(p)\|_{\mathrm{op}}=O_{B,p}(n^{-1}).
\]
The looped blow-up with part sizes $n_i$ has normalized quotient $T(q)BT(q)$. Deleting its loops changes its normalized adjacency matrix by at most $1/n$ in operator norm. Min--max, with zeros appended for the graphon coordinates, gives the asserted error at $x^*$. Since $x(G_n)\in F$, the relative first-order expansion at $x^*$ gives $h(x(G_n))=H+O(n^{-1})$, while $x(G)\in F$ gives the upper bound $H$ for every graph.
\end{proof}

Suppose $h$ extends to a Lipschitz function $\widetilde h$ on an open neighborhood $U$ of $F$. By compactness of $F$ and~\eqref{eq:raw-clipped}, all $z(G)$ lie in $U$ for sufficiently large $n$. Then $|\widetilde h(z(G))-h(x(G))|=O(n^{-1})$ uniformly in $G$, so Theorem~\ref{thm:finite-blowup} gives
\[
 \left|\max_{G\in\mathcal G_n}\widetilde h(z(G))-H\right|=O(n^{-1}).
\]

For the single-index maximum $L_k(n)$, the union of $k$ cliques of equal mass gives $\ell_k\ge1/k$. Thus the optimizing $k$th eigenvalue is positive for large $n$, and Theorem~\ref{thm:finite-blowup} gives $L_k(n)=n\ell_k+O_k(1)$. Blow-ups of one template on at most $U_k$ parts achieve this error. For $k=5$, Sivashankar, Tang and Wakhare~\cite[Section 5 and Appendix C]{STW} obtain $\ell_5\ge(1007+1076\sqrt2)/10937$ by doubling eleven signed types to give an ordinary graphon on twenty-two parts.

For a linear objective with nonnegative coefficients $a_i,b_j$ on the magnitudes, put
\[
 H=\max_W\left(\sum_{i\in I}a_i\mu_i(W)+\sum_{j\in J}b_j\nu_j(W)\right)
\]
in the chosen model. In terms of adjacency eigenvalues, the coefficients are $a_i\ge0$ at the upper end and $-b_j\le0$ at the lower end. An endpoint-valued graphon attaining $H$ exists by Corollary~\ref{cor:domination}. The following error bound depends on its order $m$ and is uniform in its part masses.

\begin{corollary}\label{cor:finite-linear}
If an $m$-part endpoint-valued graphon attains $H$ and $n\ge m+\max(I\cup J)$, then
\[
 0\le nH-\max_{G\in\mathcal G_n}
 \left(\sum_{i\in I}a_i\lambda_i(A_G)
              -\sum_{j\in J}b_j\lambda_{n-j+1}(A_G)\right)
 \le (m-1)H+\sum_{i\in I}a_i+\sum_{j\in J}b_j.
\]
\end{corollary}

\begin{proof}
Replacing $z(G)$ by $x(G)$ can only increase the linear objective, so its unnormalized value is at most $nH$. For the lower bound, let $B$ and $p$ be the block matrix and mass vector of the attaining graphon, and put $t=(n-m+1)/n$. Allocate $\lceil ntp_i\rceil$ vertices to part $i$ and distribute the remaining vertices arbitrarily. This is possible because the sum of the ceilings is less than $nt+m=n+1$.

Since the $i$th rounded part has mass at least $tp_i$, we can choose a subset of mass $tp_i$ in it. The compression of the looped graphon operator to the span of the normalized indicators of these subsets has matrix $tQ(B,p)$, so min--max for the operator and its negative bounds each rounded magnitude below by $t$ times the original magnitude. The looped blow-up has rank at most $m$ and at least $n-m\ge\max(I\cup J)$ zero eigenvalues. Its selected matrix eigenvalues therefore give exactly the graphon magnitudes after normalization and reversal of the lower signs. Removing its loops shifts each unnormalized eigenvalue by at most one. The resulting value is at least $ntH-\sum_i a_i-\sum_j b_j$, as required.
\end{proof}

\subsection{Homogeneous objectives}
Let $\Phi:\RR^{|I|+|J|}\to\RR$ be continuous and positively homogeneous of degree $\alpha>0$, meaning that $\Phi(tz)=t^\alpha\Phi(z)$ for $t>0$. In either model,
\begin{equation}\label{eq:homogeneous-limit}
 \lim_{n\to\infty}\frac{1}{n^\alpha}\max_{G\in\mathcal G_n}\Phi(\Lambda_{I,J}(G))
   =\max_{W}\Phi\bigl(\pi_{I,J}(W)\bigr)=\max_{x\in F}\Phi(x).
\end{equation}

Indeed, $n^{-\alpha}\Phi(\Lambda_{I,J}(G))=\Phi(z(G))=\Phi(x(G))+o(1)$ uniformly in $G$ by~\eqref{eq:raw-clipped} and uniform continuity on a compact neighborhood of $F$. This proves the upper bound. More generally, if the graphons of $G_n$ converge in cut distance to $W$, then $x(G_n)\to\pi_{I,J}(W)$ by Lemma~\ref{lem:compact}, so the normalized objectives converge to $\Phi(\pi_{I,J}(W))$. To obtain the lower bound, sample an ordinary maximizing graphon on $n$ vertices~\cite[Lemma~10.16]{Lovasz}. In the signed case, sample $(1+W)/2$ for a maximizing signed graphon $W$, marking edges positive and nonedges negative. Setting the diagonal to zero changes the resulting graphon only on vertex squares of total area $1/n$. In both cases we thus obtain a sequence converging in cut distance to a maximizing graphon.

If $\Phi$ is nondecreasing on coordinatewise comparable pairs in $F$, Corollary~\ref{cor:domination} gives a maximizing tuple with an endpoint-valued template of bounded order. If the inequality is strict on distinct comparable pairs, every maximizing tuple is Pareto-maximal and has such a template. Rounding as in Theorem~\ref{thm:finite-blowup} gives a sequence of blow-ups approaching each such tuple. When $\Phi$ is also Lipschitz on a neighborhood of $F$, rounding gives a lower estimate within $O(n^{\alpha-1})$ of $n^\alpha\max_F\Phi$, and~\eqref{eq:raw-clipped} gives the corresponding upper estimate.

For example, $\lambda_1+\lambda_n$ corresponds to $\mu_1-\nu_1$. Its normalized maximum tends to $1$ by~\eqref{eq:homogeneous-limit}, since $\mu_1-\nu_1\le1$ and the constant graphon $W\equiv1$ attains equality. Its negative coefficient on $\nu_1$ places it outside the coordinate-increasing case of the finite-step reduction.

For a degree-two example, take $\Phi(x,y)=xy$, which is coordinatewise nondecreasing on the nonnegative quadrant. Its maximum on the signed unit quarter disk for $(\mu_1,\nu_1)$ is $1/2$. The maximum-value identity following Corollary~\ref{cor:transfer-sums} scales this by $2^{-2}$. On the ordinary quarter disk for $(\mu_2,\nu_1)$ in Proposition~\ref{prop:mixed-quarter-disk}, the maximizing pair is $x=y=1/(2\sqrt2)$. Equation~\eqref{eq:homogeneous-limit} now gives
\[
 \lim_{n\to\infty}\frac{1}{n^2}\max_{|V(G)|=n}
       \bigl(-\lambda_2(G)\lambda_n(G)\bigr)
     =\max_W\mu_2(W)\nu_1(W)=\frac18 .
\]

\section*{Acknowledgements}
The author used OpenAI's ChatGPT to explore proof strategies, check arguments, and draft and revise the manuscript. The author takes full responsibility for its contents.

\end{document}